\documentclass[11pt,reqno]{amsart}
\usepackage[letterpaper,textwidth=15.6cm,textheight=22.5cm,centering]{geometry}
\usepackage{amssymb,mathtools,microtype}
\usepackage{xcolor}
\usepackage{tikz}
\usepackage{graphicx}
\usetikzlibrary{arrows.meta}
\usepackage[hidelinks,bookmarksnumbered=true]{hyperref}
\hypersetup{
	pdftitle={Rigidity of stationary convex polygons for Dirichlet torsion},
	pdfsubject={The discrete Serrin problem for torsion and a flow proof of the polygonal Saint-Venant inequality},
	pdfkeywords={torsional rigidity, convex polygons, discrete Serrin problem, geometric flows}}
\allowdisplaybreaks[2]
\newtheorem{theorem}{Theorem}[section]
\newtheorem{lemma}[theorem]{Lemma}
\newtheorem{proposition}[theorem]{Proposition}
\newtheorem{corollary}[theorem]{Corollary}
\theoremstyle{remark}
\newtheorem{remark}[theorem]{Remark}
\numberwithin{equation}{section}

\newcommand{\R}{\mathbb R}
\newcommand{\T}{\mathbb T}
\newcommand{\F}{\mathcal F}
\newcommand{\X}{\mathcal X}
\newcommand{\av}[1]{\left\langle #1\right\rangle}
\newcommand{\dd}{\,\mathrm{d}}
\newcommand{\grad}{\nabla}
\newcommand{\divergence}{\operatorname{div}}
\newcommand{\diam}{\operatorname{diam}}
\newcommand{\ii}{\mathrm{i}}
\newcommand{\eps}{\varepsilon}

\newcommand{\vpi}{\varpi}

\newcommand{\jm}{\mathcal J}
\newcommand{\AM}{\mathbb M}

\newcommand{\Eu}{\mathcal E_{\mathrm{circ}}}
\newcommand{\Gt}{\mathcal G_{\mathrm{ang}}}

\newcommand{\Rr}{R_0}
\newcommand{\aff}{\widetilde{f}}
\newcommand{\tang}{\mathbf t}
\newcommand{\TT}{\mathcal T}

\title[Rigidity of stationary convex polygons]
{Rigidity of stationary convex polygons\\ for Dirichlet torsion}
\date{}

\author{Changfeng Gui}
\address{Department  of  Mathematics,  University  of  Macau,  Macau  SAR,  P. R. China}
\address{Zhuhai UM Science and Technology Research Institute, Hengqin, Guangdong, 519031,  P. R. China}
\email{changfenggui@um.edu.mo}
\author{Yeyao Hu}
\address{School of Mathematics and Statistics, HNP-LAMA, Central South University, Changsha, Hunan 410083, P. R. China}
\email{huyeyao@gmail.com}
\author{Yong Huang}
\address{School of Mathematics, Hunan University, Changsha, P.R. China.}
\email{huangyong@hnu.edu.cn}

\author{Qinfeng Li}
\address{School of Mathematics, Hunan University, Changsha, P.R. China.}
\email{liqinfeng1989@gmail.com}

\author{Hang Yang}
\address{School of Mathematics, Hunan University, Changsha, P.R. China.}
\email{hangyang0925@gmail.com}

\begin{document}
	
	\begin{abstract}
		We prove that a convex polygon is stationary for torsional rigidity under area-preserving variations of its vertices if and only if it is regular. This resolves the discrete Serrin problem for torsion in the class of convex polygons. Stationarity is characterized by two conditions on the squared normal derivative of the torsion function. Its average is the same on all sides, and its center of mass on each side coincides with the midpoint. For prescribed side normals and area, the first condition alone determines the polygon uniquely up to translation. Once the first condition holds, allowing the normals to vary shows that the second condition forces them to be equally spaced, and hence the polygon to be regular. As an application, we give a new proof of the polygonal Saint-Venant inequality for convex polygons, including its equality case, by constructing two area-preserving flows that deform any nonregular convex polygon into a regular one while preserving the number of sides and strictly increasing torsional rigidity.
	\end{abstract}
	
	\maketitle
	
	\section{Introduction}\label{intro}
	
	Let $\Omega\subset\R^2$ be a bounded open set of positive area. Its
	torsion function $u_\Omega\in H^1_0(\Omega)$ is the unique weak
	solution of $-\Delta u_\Omega=1$ in $\Omega$, and its torsional
	rigidity is given by
	\[
	T(\Omega):=\int_\Omega u_\Omega\dd x
	=\max_{v\in H^1_0(\Omega)}
	\left\{2\int_\Omega v\dd x-\int_\Omega|\nabla v|^2\dd x\right\}.
	\]
	The classical Saint-Venant inequality, conjectured in \cite{SV}
	and proved by P\'olya \cite{Polya1948}, states that
	\begin{equation}\label{eq:SV}
		T(\Omega)\le T(\Omega^\sharp)=\frac{|\Omega|^2}{8\pi},
	\end{equation}
	where $\Omega^\sharp$ is a disk of the same area as $\Omega$.
	See \cite{BDPV} for its sharp quantitative form. Let $\nu$ denote
	the outward unit normal. Serrin's symmetry theorem \cite{Serrin}
	states that a bounded connected smooth domain on whose boundary
	$\partial_\nu u_\Omega$ is constant must be a disk.
	
	We seek a polygonal analogue of Serrin's theorem. Fix $N\ge3$.
	The P\'olya--Szeg\H{o} conjecture \cite[p.~158]{PS} on maximization
	at fixed area has recently been settled by Bogosel, Bucur and
	Fragal\`a \cite{global} and Wang \cite{Wang}. Their results identify
	the regular $N$-gon as the unique maximizer, up to congruence, among
	simple polygons with at most $N$ sides.
	
	We call a polygon \emph{stationary} if the first variation of $T$
	vanishes for every motion of its vertices that preserves area to
	first order. Must every stationary $N$-gon be regular?
	Fragal\`a~\cite[slide~24]{discrete} formulated this discrete Serrin
	conjecture for both torsion and the first Dirichlet eigenvalue in
	terms of two conditions.
	Fragal\`a and Velichkov \cite{FV} settled the triangular case.
	For $N\ge4$, the question of whether nonregular stationary polygons
	exist was raised by Bogosel and Bucur \cite[Remark~4.4]{BB} and by
	Bonacini, Cristoferi and Topaloglu \cite[Section~4]{BCT}. We answer
	this question in the convex class for every $N\ge3$.
	
	\medskip
	\noindent\textbf{Motivation.}
	This paper grew out of a study of geometric flows by three of us
	(Huang, Li and Yang) with S.~Xie~\cite{HLXY}. Since Steiner symmetrization may increase the
	number of sides, we sought continuous deformations that preserve
	both area and the number of sides while increasing torsional
	rigidity. In that work we constructed such deformations for
	triangles and rhombi~\cite[Theorems~1.3--1.5]{HLXY}.
	In particular, by changing the heights of a triangle and rescaling
	to preserve area, one can deform any triangle into an equilateral
	one in at most two steps, passing through an isosceles triangle.
	This gives a proof of the triangular case without symmetrization.
	
	Which deformations should one consider for a general convex
	polygon? Let $P\subset\R^2$ be a bounded open convex polygon of
	area $A$ with exactly $N$ vertices $p_i$ (the extreme points of
	$\overline P$), labelled counterclockwise with cyclic indices.
	Write $u=u_P$, $T=T(P)$, $m=T/A$ and $\F=T/A^2$.
	On the side $e_i=[p_i,p_{i+1}]$ of length $\ell_i$ and outward
	unit normal $n_i$, measure arclength $\sigma$ from $p_i$.
	We set $g=|\nabla u|$ on $\overline P$. On each open side,
	$g=-\partial_\nu u$, and $g$ vanishes at the vertices by Lemma~\ref{corner}.
	
	The two quantities in Fragal\`a's conditions~\cite[slide~24]{discrete}
	also arise in our earlier work~\cite{HLXY}. On $e_i$ they are,
	respectively,
	\[
	\frac{1}{\ell_i}\int_{e_i}g^2\dd\sigma,\qquad
	\int_{e_i}(\sigma-\ell_i/2)g^2\dd\sigma .
	\]
	We write (Par) for the condition that the average of $g^2$ is the
	same on every side, and (Rot) for the condition that each centered
	first moment vanishes:
	\[
	\text{(Par)}\quad \frac1{\ell_i}\int_{e_i}g^2\dd\sigma\ \text{is independent of } i,
	\qquad
	\text{(Rot)}\quad \int_{e_i}(\sigma-\ell_i/2)g^2\dd\sigma=0 .
	\]
	For a nonsquare rectangle we showed that the average is strictly
	larger on a longer side~\cite[Proposition~1.11]{HLXY}, while on a
	rhombus all four averages coincide by symmetry.
	
	The centered first moment also appears in the work of Fragal\`a
	and Velichkov~\cite{FV}, for the same reason as in our stretching
	flows: the first variation involves weights that are affine on a
	side and vanish at its midpoint, that is, multiples of
	$\sigma-\ell_i/2$. Writing $g$ in the arclength coordinate on
	$e_i$ and pairing points equidistant from the midpoint gives
	\[
	\int_{e_i}(\sigma-\ell_i/2)g^2\dd\sigma
	=\int_0^{\ell_i/2} t
	\left[g^2(\ell_i/2+t)-g^2(\ell_i/2-t)\right]\dd t.
	\]
	
	Thus (Rot) says that the center of mass of each side with density
	$g^2$ is its midpoint; every rectangle satisfies it by symmetry.
	Although (Par) allows all rhombi and (Rot) all rectangles, Fragal\`a
	conjectured that only regular polygons satisfy both.
	
	To see how the two conditions arise, consider a perturbation of the vertices
	$p_i(t)=p_i+tv_i$. By affine interpolation, the normal
	velocity on $e_i$ is given by
	\[
	\begin{aligned}
		v_{\nu,i}(\sigma)
		&=\left(1-\frac{\sigma}{\ell_i}\right)v_i\cdot n_i
		+\frac{\sigma}{\ell_i}v_{i+1}\cdot n_i
		=a_i+b_i\left(\sigma-\frac{\ell_i}{2}\right),
	\end{aligned}
	\]
	where
	\[
	a_i=\frac{v_i+v_{i+1}}{2}\cdot n_i,\qquad
	b_i=\frac{(v_{i+1}-v_i)\cdot n_i}{\ell_i}.
	\]
	Geometrically, $a_i$ is the normal velocity of the
	midpoint of $e_i$, while $-b_i$ is the angular velocity
	of its outward normal. Thus the two terms correspond,
	respectively, to a parallel displacement of the supporting
	line and a rotation about the midpoint of the side.
	
	Conversely, the coefficients $a_i,b_i$ can be prescribed
	independently on all sides. Indeed, at each vertex $p_i$,
	the two conditions
	\[
	v_i\cdot n_{i-1}=v_{\nu,i-1}(\ell_{i-1}),\qquad
	v_i\cdot n_i=v_{\nu,i}(0)
	\]
	uniquely determine $v_i$, since the adjacent normals
	are linearly independent.
	
	By the scale invariance of $\F=T/A^2$, stationarity of $T$
	under the area constraint is equivalent to $D\F[v]=0$
	for every vertex velocity $v$. Hadamard's formula gives
	\[
	\begin{aligned}
		A^2D\F[v]
		={}&\sum_{i=1}^N a_i
		\int_{e_i}(g^2-2m)\dd\sigma
		+\sum_{i=1}^N b_i
		\int_{e_i}\left(\sigma-\frac{\ell_i}{2}\right)
		g^2\dd\sigma .
	\end{aligned}
	\]
	The independent variations of $a_i$ and $b_i$ give precisely
	Fragal\`a's conditions (Par) and (Rot), respectively. Testing with
	a dilation fixes the common average in (Par) at $2m$
	(Proposition~\ref{variation}).
	
	\begin{theorem}\label{generalrigid}
		Let $P\subset\R^2$ be a bounded open convex $N$-gon, $N\ge3$, with
		torsion function $u$. Set $m=T(P)/|P|$ and $g=-\partial_\nu u$ on the open
		sides. On each side $e_i=[p_i,p_{i+1}]$ of length $\ell_i$, let $\sigma$
		denote arclength from $p_i$.
		Then $P$ is stationary for torsional rigidity under all vertex
		variations that preserve area to first order if and only if $P$ is regular.
		Equivalently, $P$ is regular if and only if both of the following
		identities hold for every $i=1,\ldots,N$:
		\begin{equation}\label{mom}
			\begin{aligned}
				\text{(Par)}\qquad &\frac1{\ell_i}\int_{e_i}g^2\dd\sigma=2m,\\
				\text{(Rot)}\qquad &\int_{e_i}(\sigma-\ell_i/2)g^2\dd\sigma=0.
			\end{aligned}
		\end{equation}
	\end{theorem}
	
	Fragal\`a and Velichkov~\cite{FV} showed that all triangles satisfy
	(Par) (see also~\cite[slide~25]{discrete}). Indeed, moving a side
	parallel to itself preserves similarity and hence $T/A^2$. They
	also proved that (Rot) on one side is equivalent to equality of
	the other two sides, so (Rot) characterizes equilateral triangles.
	
	In our earlier work~\cite[Theorem~1.6 and its proof]{HLXY}
	we obtained a related rigidity result by stretching a triangle at a
	fixed angle. If $q$ is the ratio of the two adjacent side lengths,
	then $\dd(T/A^2)/\dd q<0$ for $q>1$. Symmetry under $q\mapsto1/q$
	shows that $q=1$ is the unique stationary point.
	
	Like Fragal\`a and Velichkov, we used the moving plane method. In a triangle, reflection
	across the perpendicular bisector of the base maps one of the two
	parts into the other. Unless this line is an axis of symmetry, the
	Hopf lemma strictly orders the values of $g$ at points of the
	open side paired by this reflection \cite{FV,HLXY}. For a general
	convex polygon neither inclusion need
	hold. Even concavity of $g$ on a side (Lemma~\ref{strict}) does not
	tell us on which side of the midpoint the center of mass of $g^2$
	lies.
	
	\medskip
	\noindent\textbf{Solving (Par) at fixed normals.}
	We call $P$ \emph{balanced} if it satisfies (Par), that is, if
	it is stationary under area-preserving parallel displacements of
	the sides. In our earlier work~\cite[p.~30, Question~7.1 and the
	paragraph following it]{HLXY} we asked whether every balanced
	quadrilateral is a kite and proposed studying (Par) alone for $N\ge5$.
	
	We first classify all balanced convex polygons and then study
	(Rot) on this family. For prescribed area and admissible outward
	normals, we prove that (Par) determines a unique polygon up to
	translation. Its translates are exactly the maximizers of $T$
	with these data. This reduces (Rot) to a problem in the angles
	between consecutive normals.
	
	For prescribed normals, Bucur and Fragal\`a \cite[Theorem~1.4]{BF}
	proved uniqueness up to translation under a perimeter constraint
	for $N\ge4$. To see the difference for an area constraint, write
	the supporting line of $e_i$ as $x\cdot n_i=h_i$ and call $h_i$
	its \emph{support number}. With normals fixed, the derivative of
	the perimeter with respect to $h_i$ depends only on the normals.
	The corresponding derivative of area is the unknown length $\ell_i$.
	
	Write $\alpha_i$ for the counterclockwise angle from $n_i$ to
	$n_{i+1}$. We call the ordered normals \emph{admissible} if
	their successive angular gaps, the exterior angles, satisfy
	\[
	\alpha=(\alpha_i)_{i=1}^N\in\mathcal D
	:=\left\{\alpha\in(0,\pi)^N:\sum_i\alpha_i=2\pi\right\}.
	\]
	The pair $(\alpha,n_1)$ determines all the normals.
	Since $\F$ is invariant under similarities, we work in the space
	$\X$ of labelled convex $N$-gons with $A=1$ and vertex mean
	$\bar p=N^{-1}\sum_i p_i=0$.
	
	To reach balance we move each side parallel to itself. A side
	lengthens when the average of $g^2$ on it is below $2T$ and shortens
	when the average is above $2T$. The following theorem gives the
	precise evolution law on $\X$.

	\begin{theorem}\label{fixednormal}
		Let $N\ge3$ and prescribe unit outward normals $n_1,\ldots,n_N$ in
		counterclockwise order, with successive angular gaps $\alpha_i\in(0,\pi)$
		summing to $2\pi$. For every $A>0$ there is, up to translation, a unique
		balanced convex $N$-gon of area $A$ with these normals.
		Let $\X$ denote the space of labelled convex $N$-gons of unit area and zero
		vertex mean. The balanced polygon $\widehat P(\alpha,n_1)\in\X$ with
		the prescribed normals depends real analytically on $(\alpha,n_1)\in
		\mathcal D\times\mathbb S^1$, where $\mathcal D=\{\alpha\in(0,\pi)^N:\sum_i\alpha_i=2\pi\}$.
		For any initial polygon in $\X$ with these normals, consider the
		flow in $\X$ that fixes the normals and evolves the side lengths by
		\[
		\dot\ell_i=2T(P)\ell_i-\int_{e_i}g^2\dd\sigma,\qquad i=1,\ldots,N.
		\]
		This flow exists for all $t\ge0$ and converges to $\widehat P(\alpha,n_1)$.
		Torsional rigidity increases strictly unless the initial polygon is balanced.
	\end{theorem}
	
	For every $N\ge5$, Theorem~\ref{fixednormal} thus answers the
	question we raised after \cite[Question~7.1]{HLXY} in the convex class.
	The admissible lists of normals parametrize all balanced convex
	$N$-gons of fixed area up to translation. For $N=4$ the answer to
	the kite question is negative. Any four pairwise distinct
	exterior angles in $\mathcal D$ give a counterexample.
	
	In fact, a balanced convex quadrilateral is a kite (rhombi included)
	if and only if two opposite angles are equal. Necessity follows by
	symmetry. Conversely, suppose after cyclic relabelling that
	$\alpha_1=\alpha_3$. The reflection interchanging $n_1$ and $n_4$
	also interchanges $n_2$ and $n_3$. By uniqueness, the balanced
	representative with zero vertex mean is invariant under this
	reflection, which fixes $p_1$ and $p_3$.
	
	Theorem~\ref{fixednormal} is reminiscent of the planar discrete
	Minkowski theorem. For admissible normals $n_i$, positive side
	lengths $a_i$ determine a convex polygon with these normals,
	unique up to translation, if and only if $\sum_{i=1}^N a_i n_i=0$.
	For this theorem and Aleksandrov's variational approach, see the
	survey by one of us (Huang) with D.~Yang and G.~Zhang~\cite[Sections~2.1 and~5.2]{HYZ}. In Theorem~\ref{fixednormal} the lengths are
	unknown. Among all positive solutions of the closure relation,
	balance and the prescribed area select exactly one length vector.
	
	\medskip
	\noindent\textbf{Coordinates from the torsion function.}
	Our joint work with S.~Xie and R.~Yao on nodal lines in triangles~\cite{LXYY}
	suggested the outward normal angle $\theta=\arg(-\nabla u)$ of the
	level curve of $u$ as our first coordinate. The second grew out of a
	monotonicity formula in our work with C.~Wang and L.~Xu on the
	Liouville equation~\cite[Lemma~6.2 and Remark~6.3]{GLWX}. For torsion in a bounded convex planar domain,
	the classical $P$-function
	\[
	s=u+\tfrac12|\nabla u|^2
	\]
	increases strictly along the trajectories of $\nabla u$ away from
	the unique maximizer of $u$. We call $s$ the \emph{height}.
	For the steady Euler flow with stream function $u$, the flow angle
	differs from $\theta$ by a constant and the pressure is $-s$ up to
	a constant. The pressure--angle identity and its level-set interpretation in
	our earlier work on Euler flows~\cite{GXX,GLXX} thus give the
	orthogonality of the two families of curves. Here we show that $(\theta,s)$
	determines the point uniquely away from the maximizer, where the
	normal is undefined. Indeed, each regular level curve has exactly
	one point with a prescribed normal, and $s$ increases strictly with
	$u$ even when $\theta$ is held fixed (Section~\ref{coords}).
	
	For a polygon $P$ with maximizer $c$, these orthogonal coordinates
	map $P\setminus\{c\}$ onto a cylinder with one vertical slit per side:
	on $e_i$ the angle is constant and $s=g^2/2$. Each height strictly
	between zero and the maximum on $e_i$ corresponds to two points, one
	on each bank of the slit, whose distance along $e_i$ is the length
	of the interval on which $g^2/2$ exceeds that height.
	
	When the sides move parallel to themselves, the derivative of
	$u$ at fixed interior points is harmonic and has boundary values
	equal to $g$ times the normal speed of each side. Its quotient by
	$|\nabla u|$ thus takes the same constant value on both banks of
	each slit. Estimating the energy of this quotient on horizontal
	slices shows that at balance the second variation of $T$ at fixed
	area and normals is strictly negative except for translations.
	We then show that the parallel flow increases torsional rigidity and prevents
	short sides from disappearing. Compactness, local stability and
	connectedness of the family with prescribed normals imply convergence
	to a unique balanced polygon.
	
	\medskip
	\noindent\textbf{Solving (Rot) on the balanced family.}
	By Theorem~\ref{fixednormal} and rotation invariance, the torsional
	rigidity of a balanced polygon of area one depends only on its
	exterior angles. Write
	\[
	\TT(\alpha)=T(\widehat P(\alpha,n_1)).
	\]
	As the normals rotate, the supporting lines adjust to maintain
	balance and area. By (Par) all terms involving the midpoint
	velocities $a_i$ drop out of the first variation of $\F$, leaving
	only the centered first moments. Thus on this family (Rot) is
	equivalent to $D\TT(\alpha)=0$.
	
	Adapting the construction of two of us (Li and Yang) for Robin
	torsion~\cite{LY}, we normalize
	an Airy stress function $W$ so that its gradient vanishes at every
	vertex of a balanced polygon. Its increments along the sides recover the
	centered first moments. For a variation $V=(V_i)$ of the exterior
	angles, with $V_i=\dot\alpha_i$, this gives
	\[
	D\TT(\alpha)[V]=\sum_i W(p_{i+1})V_i,
	\qquad \sum_i V_i=0,
	\]
	for the unit-area representative. Thus criticality means that all
	vertex values of $W$ coincide. We compare these values by integrating
	at fixed normal angle from each vertex to the maximum point of $u$.
	At stationarity the second Fourier harmonic of the resulting equation
	bounds the largest exterior angle. In this range we construct an
	angular variation with strictly positive first derivative whenever the
	angles are unequal. Thus we determine the sign of a single linear
	combination of the centered moments without having to compare
	$g^2$ pointwise on the two halves of each side.
	The estimate uses the difference between the angular Dirichlet
	energy and the squared $L^2$ norm of a mean-zero function. This
	difference vanishes on the first Fourier harmonic, the part spanned
	by $\cos\theta$ and $\sin\theta$. We estimate that part separately
	using the concavity of $g$ on each side. Hence the only critical point of $\TT$ is
	$\alpha^*=(2\pi/N,\ldots,2\pi/N)$. Since the regular polygon is
	balanced by symmetry, Theorem~\ref{fixednormal} completes the
	proof of Theorem~\ref{generalrigid}.
	
	\medskip
	\noindent\textbf{The polygonal Saint-Venant inequality.}
	P\'olya and Szeg\H{o} \cite{PS} proved the triangular and
	quadrilateral cases of their conjecture by Steiner symmetrization.
	Subsequent progress included comparisons under an asymmetry
	condition~\cite{FGL}, our work on strict monotonicity along regular
	polygons~\cite{GHLZ} and on a quantitative inequality for tangential
	polygons~\cite{GHL}, and local maximality results~\cite{Bog,local},
	before the global results of~\cite{global,Wang}. Our rigidity theorem
	leads to a different proof in the convex class, based on a
	continuous deformation that preserves area and the number of sides.
	For the Robin analogue, see our work on tangential polygons~\cite{GHLY}
	and the work of one of us (Yang) with Chen and Cheng on simple
	polygons~\cite{CCY}.
	
	\begin{corollary}\label{generalbest}
		Let $N\ge3$ and let $R_N$ be a regular $N$-gon of area one.
		For every convex $N$-gon $P$ of area $A$, the torsional rigidity satisfies
		\[
		T(P)\le A^2T(R_N),
		\]
		with equality if and only if $P$ is regular.
	\end{corollary}
	
	After normalizing the area, we first use the parallel flow of
	Theorem~\ref{fixednormal} to reach, in the limit, the balanced
	polygon with the original normals. We then evolve the normals
	within the balanced family, taking their angular velocities to be
	the negatives of the centered first moments. The derivative of
	$\TT$ is the sum of the squares of these moments. A compactness
	argument excludes coalescence of consecutive normals along the
	second flow, and Theorem~\ref{generalrigid} then ensures convergence
	to the regular polygon. The two flows, illustrated in
	Figure~\ref{fig:pentagon-flows}, thus yield the successive comparisons
	\begin{equation}\label{twoflows}
		\frac{T(P)}{A^2}\le \TT(\alpha)\le \TT(\alpha^*)=T(R_N).
	\end{equation}
	Equality in the first step characterizes balance, and equality in
	the second characterizes equal exterior angles. Integrating the
	two rates of increase splits the deficit $T(R_N)-T(P)/A^2$ into
	two nonnegative terms, as shown in \eqref{flowdeficit}.
	
	\medskip
	\noindent\textbf{A unified geometric flow approach.}
	Steiner symmetrization proves both the classical Saint-Venant and
	Faber--Krahn inequalities. Our two-stage flow method plays the same
	role for convex polygons while preserving the number of sides.
	For the first Dirichlet eigenvalue $\lambda_1$, balance means that
	the squared normal derivative of a first eigenfunction has the
	same average on every side. We first minimize $\lambda_1$ at fixed
	area and normals, then vary the normals within this balanced family.
	This proves the polygonal Faber--Krahn inequality
	$A\lambda_1(P)\ge\lambda_1(R_N)$, with equality precisely for
	regular polygons. We will present this proof and the corresponding
	rigidity theorem for stationary convex polygons in a separate paper.
	
	\medskip
	\noindent\textbf{Organization of the paper.}
	Section~\ref{preliminary} develops the first variation formula and
	the normal-angle and height coordinates. Sections~\ref{supportvar}
	and \ref{parallel} establish stability and uniqueness at fixed
	normals, proving Theorem~\ref{fixednormal}. Section~\ref{dagraph}
	reduces stationary rigidity to Proposition~\ref{geogain}, proved in
	Sections~\ref{elimination}--\ref{xenergy}. Finally,
	Section~\ref{application} establishes the two-stage monotone
	deformation and proves Corollary~\ref{generalbest}.
	
	\section{The torsion function and its level curves}\label{preliminary}
	
	\subsection{Boundary estimates}
	\leavevmode The $H^2$ regularity of the torsion function on a bounded convex
	polygon $P$ is standard. It follows, for example, from
	Grisvard~\cite[Theorem~3.2.1.2]{Grisvard} since $1\in L^2(P)$.

	\begin{lemma}\label{corner}
		Let $P\subset\R^2$ be a bounded open convex polygon and let
		$u\in H^1_0(P)$ be the weak solution of
		\[
		-\Delta u=1\quad\text{in }P,\qquad u=0\quad\text{on }\partial P.
		\]
		Then $u>0$ in $P$, $u\in H^2(P)\cap C^1(\overline P)$, and $u$ is
		analytic up to the relative interior of each side. At every vertex $p$
		of interior angle $\omega$, for every $1<\gamma<\min\{2,\pi/\omega\}$,
		\[
		|D^ju(x)|=O\bigl(|x-p|^{\gamma-j}\bigr),\qquad j=0,1,2,
		\quad\text{as }x\to p\text{ in }P.
		\]
		On every open side, the boundary flux with respect to the outward unit normal $\nu$ satisfies
		\[
		0<g=-\partial_\nu u\leq\diam(P)/2.
		\]
	\end{lemma}
	\begin{proof}
		Poincar\'e's inequality on the bounded polygon makes the Dirichlet
		form coercive on $H^1_0(P)$, so the Lax--Milgram theorem gives the unique weak
		solution. Comparison with disks and with $y(b-y)/2$ in a containing
		strip $0<y<b$ gives positivity and continuity up to the boundary.
		At an open side $y=0$, odd reflection of the harmonic function
		$u+y^2/2$ gives analyticity. A tangent interior disk and the strip
		with $b=\diam P$ give the two bounds on $g$.
		
		Measure $\phi$ from the angle bisector and choose
		$\gamma<\kappa<\pi/\omega$. Since
		\[
		-\Delta(r^\gamma\cos\kappa\phi)
		=(\kappa^2-\gamma^2)r^{\gamma-2}\cos\kappa\phi
		\]
		and $\cos\kappa\phi$ is uniformly positive, a large multiple of
		this barrier dominates $u$ on a truncated sector by comparison.
		On balls of radius comparable to $r$, subtract a quadratic particular
		solution of size $O(r^2)$ and reflect at a side if necessary.
		The interior harmonic estimates then give the asserted derivative
		bounds. In particular $\grad u\to0$ and
		$\int_0^\eps r^{2\gamma-3}\dd r<\infty$.
	\end{proof}
	
	\begin{remark}[Uniform control near a shrinking side]\label{uniform}
		For polygons of uniformly bounded diameter contained in sectors of
		opening at most $\omega_0<\pi$ with poles at bounded distance, the
		same barrier gives $u\le Cr^\gamma$ uniformly, even for a truncated
		corner. Here $1<\gamma<\min(2,\pi/\omega_0)$.
		At a side point at distance $r$ from the pole, use coordinates
		$(x,y)$ centered there with $y$ inward. Put $a=r/2$. In the
		intersection with $B_a$ compare $u$ with
		\[
		y(a-y)/2+Cr^\gamma (x^2-y^2+2ay)/a^2 .
		\]
		The second term is harmonic, nonnegative for $0\le y\le a$, and
		at least $Cr^\gamma$ on the upper semicircle since
		$x^2-y^2+2ay=a^2+2y(a-y)$ there. Taking the inward derivative gives
		\begin{equation}\label{short}
			g\leq C(r^{\gamma-1}+r).
		\end{equation}
		The estimate is independent of the length of the side.
	\end{remark}
	
	\subsection{Hadamard's formula for polygons}
	For volume and boundary formulas for derivatives of Dirichlet
	energies on polygons, see Laurain~\cite{Laurain}. The decomposition
	of polygonal variations into side translations and rotations is
	discussed in \cite[Definitions~2.1--2.2 and Remark~2.6]{BCT}.
	We derive both the volume formula \eqref{stress} and Hadamard's
	boundary formula \eqref{had} for $\F$.
	
	\begin{proposition}\label{variation}
		Let $P\subset\R^2$ be a bounded open convex $N$-gon with vertices
		$p_1,\ldots,p_N$ in counterclockwise order and torsion function $u$. Set
		\[
		A=|P|,\qquad T=\int_P u\dd x,\qquad m=T/A,\qquad \F(P)=T/A^2.
		\]
		Then $\F$ depends real analytically on the vertices of $P$.
		Given vertex velocities $v_1,\ldots,v_N\in\R^2$, let $v$ be any Lipschitz
		field on $\overline P$ whose normal component on each side agrees with
		that of the affine interpolation of the endpoint velocities. Write
		$g=-\partial_\nu u$ on the open sides. With $I$ the identity matrix and
		$B:C=\operatorname{tr}(B^{\mathsf T}C)$, the first variation is
		\begin{align}
			A^2 D\F[v]
			&=\int_P\big((2u-|\grad u|^2-2m)I+2\grad u\otimes\grad u\big):Dv\dd x \label{stress}\\
			&=\int_{\partial P}(g^2-2m)v\cdot\nu\dd\sigma.\label{had}
		\end{align}
		In particular, $P$ is stationary for $T$ at fixed area if and only if
		both moment conditions in \eqref{mom} hold on every side.
	\end{proposition}
\begin{proof}
To prove analytic dependence, fix $q\in P$ and triangulate $P$ by $\Delta_i=\operatorname{conv}\{q,p_i,p_{i+1}\}$. For nearby vertices, $q$ remains interior and this triangulation persists. Pulling the torsion problem back to the fixed reference triangles identifies $H^1_0$ of a nearby polygon with $H^1_0(P)$. If the affine map on a reference triangle has linear part $L$, the pulled-back Dirichlet form and load are represented by $(\det L)L^{-1}L^{-\mathsf T}$ and $\det L$, which depend analytically on the vertices. By Poincar\'e's inequality, the pulled-back form at the reference polygon is coercive, hence invertible by the Lax--Milgram theorem; the Neumann series then makes the pulled-back torsion function, and thus $T$, real analytic in the vertices. Since $A$ is a positive polynomial in the vertices, $\F=T/A^2$ is real analytic.

Let $v$ be the piecewise affine field on $\overline P$ with $v(p_i)=v_i$ and $v(q)=0$. Set $\Phi_t=\operatorname{Id}+tv$ and $P_t=\Phi_t(P)$ for small $t$, so $P_t$ has vertices $p_i+tv_i$ and $D\Phi_t=I+tDv$. Let $u_t$ be the torsion function of $P_t$ and $\widetilde u_t=u_t\circ\Phi_t\in H^1_0(P)$. Using
\begin{equation}\label{variational}
T(P)=\max_{\phi\in H^1_0(P)}\int_P\bigl(2\phi-|\grad\phi|^2\bigr)\dd x
\end{equation}
on $P_t$ and changing variables gives
\[
T(P_t)
=\int_P\left(2\widetilde u_t
-\left|(D\Phi_t)^{-\mathsf T}\grad\widetilde u_t\right|^2\right)\det D\Phi_t\dd x .
\]
By analytic dependence, $t\mapsto\widetilde u_t$ is differentiable in $H^1_0(P)$; write $\dot{\widetilde u}=\frac{\dd}{\dd t}\big|_{t=0}\widetilde u_t$. Differentiating at $t=0$ yields
\[
DT[v]
=\int_P\left(2\dot{\widetilde u}-2\grad u\cdot\grad\dot{\widetilde u}\right)\dd x
+\int_P\left((2u-|\grad u|^2)\divergence v
+2(\grad u\otimes\grad u):Dv\right)\dd x .
\]
The first integral vanishes because $\dot{\widetilde u}\in H^1_0(P)$ and $-\Delta u=1$. Thus
\[
DT[v]=\int_P\left((2u-|\grad u|^2)\divergence v
+2(\grad u\otimes\grad u):Dv\right)\dd x .
\]
Also $DA[v]=\int_P\divergence v\dd x=\int_{\partial P}v\cdot\nu\dd\sigma$. Since $m=T/A$ and $\F=T/A^2$,
\[
A^2D\F[v]=DT[v]-2m\,DA[v],
\]
and inserting the expression for $DT[v]$ gives \eqref{stress}, with
\[
S=(2u-|\grad u|^2-2m)I+2\grad u\otimes\grad u .
\]
To pass to the boundary, a direct calculation using $\Delta u=-1$ gives
\[
\divergence\left((2u-|\grad u|^2-2m)v+2(v\cdot\grad u)\grad u\right)=S:Dv .
\]
On each open side, $u=0$ and $\grad u=-g\nu$, so the vector field on the left has normal component $(g^2-2m)v\cdot\nu$. Removing disks around the vertices and applying the divergence theorem gives
\[
\int_P S:Dv\dd x=\int_{\partial P}(g^2-2m)v\cdot\nu\dd\sigma ;
\]
the arc terms vanish because $v$ is bounded and $\grad u$ is bounded by Lemma~\ref{corner}. This proves Hadamard's formula \eqref{had}. Since the identity depends only on the normal trace of $v$, both \eqref{stress} and \eqref{had} hold for every admissible Lipschitz field $v$.

To characterize stationarity, use $T(\lambda P)=\lambda^4T(P)$ and $A(\lambda P)=\lambda^2A(P)$; hence $\F$ is dilation invariant. For $X(x)=x$ we have $D\F[X]=0$ and $DA[X]=2A$. Every vertex velocity decomposes as $v=v_0+cX$ with $DA[v_0]=0$ and $c=DA[v]/(2A)$; therefore $D\F[v]=0$ on $\ker DA$ if and only if $D\F[v]=0$ for all $v$. Since $D\F=A^{-2}DT$ on $\ker DA$, this is precisely stationarity of $T$ under area-preserving vertex variations.

On $e_i$, the normal component of a vertex velocity is
\[
v\cdot\nu=a_i+b_i\left(\sigma-\frac{\ell_i}{2}\right).
\]
The coefficients $(a_i,b_i)_{i=1}^N$ are independent coordinates on vertex velocities: given arbitrary $a_i,b_i$, at each $p_i$ the equations
\[
v_i\cdot n_{i-1}=a_{i-1}+\frac{b_{i-1}\ell_{i-1}}2,
\qquad
v_i\cdot n_i=a_i-\frac{b_i\ell_i}2
\]
determine $v_i$ uniquely because $n_{i-1}$ and $n_i$ are linearly independent, and the piecewise affine field with these values realizes $a_i,b_i$.

If $P$ is stationary, then $D\F[v]=0$ for every $v$. By \eqref{had} and the independence of $a_i,b_i$, this is equivalent to
\[
\int_{e_i}(g^2-2m)\dd\sigma=0,
\qquad
\int_{e_i}\left(\sigma-\frac{\ell_i}{2}\right)(g^2-2m)\dd\sigma=0
\]
for every $i$. Since $\int_{e_i}(\sigma-\ell_i/2)\dd\sigma=0$, the second identity becomes $\int_{e_i}(\sigma-\ell_i/2)g^2\dd\sigma=0$. Thus the two conditions are exactly \eqref{mom}, and the converse follows from \eqref{had}.
\end{proof}
	
	For nonlocal interaction energies the boundary potential plays
	the role of $g^2$ in \eqref{mom}. Bonacini, Cristoferi and
	Topaloglu \cite[Theorem~1.2]{Riesz} proved rigidity for triangles
	and quadrilaterals under their hypotheses on the kernel. For general
	$N$, Bogosel, Bucur and Fragal\`a \cite[Theorem~3]{BBF} proved a
	corresponding result for admissible kernels, with a locality
	hypothesis for $N>3$. In this case the kernel must be supported in $B_r(0)$, and for every
	$x\in\partial P$ the set $B_r(x)\cap\partial P$ must be contained in
	the union of two consecutive sides.
	
	\subsection{Curvature of the level curves and concavity of the boundary flux}
	We need positive curvature of the level curves and control of the
	flux along a flat side. We use the concavity of $\sqrt u$ for both conclusions.
	
\begin{lemma}\label{strict}
	Let $P\subset\R^2$ be a bounded open convex polygon and let $u$ be its
	torsion function. On each side, with $\nu$ the outward unit normal, let
	$g=-\partial_\nu u$ on the relative interior, extended by zero at the
	endpoints. Then:
	\begin{enumerate}
		\item $D^2(-\sqrt u)$ is positive definite throughout $P$.
		\item $u$ has a unique maximizer $c\in P$, with $-D^2u(c)>0$, and every
		regular level curve of $u$ has positive curvature.
		\item On each side, as a function of arclength, $g$ is concave and has a
		unique maximum; moreover, $g$ is strictly increasing before its maximum
		and strictly decreasing afterwards.
	\end{enumerate}
\end{lemma}
\begin{proof}
	Set $\varrho=-\sqrt u$. By the square-root concavity theorem
	\cite{Mak,Ken}, $\varrho$ is convex in $P$. In $P$,
	\[
	\Delta\varrho=F(\varrho,\grad\varrho),
	\qquad
	F(t,p)=-\frac{1/2+|p|^2}{t},
	\qquad t<0.
	\]
	Here $F>0$, and $1/F$ is affine, hence convex, in $t$. By the constant rank
	theorem of Korevaar and Lewis \cite[Theorem~1]{KL} (see also
	\cite{CFr}), $D^2\varrho$ has constant rank in $P$. The rank is two: for
	small $\eps>0$, the function $\varrho-\eps|x|^2$ attains an interior minimum
	because $\varrho<0$ in $P$ and $\varrho=0$ on $\partial P$; there
	$D^2\varrho\ge2\eps I$. Hence $D^2\varrho>0$ throughout $P$.

	It follows that $\varrho$ has a unique minimum $c\in P$, which is also the
	unique maximizer of $u$. Since $u=\varrho^2$ and $\grad\varrho(c)=0$,
	\[
	D^2u(c)=2\varrho(c)D^2\varrho(c)<0.
	\]
	Let $\tau$ be a unit tangent to a regular level curve of $u$, and let
	\[
	\nu=-\frac{\grad u}{|\grad u|}=\frac{\grad\varrho}{|\grad\varrho|}
	\]
	be the outward unit normal to the superlevel set. With
	$\kappa=\divergence\nu$, the curvature is
	\[
	\kappa=\frac{D^2\varrho[\tau,\tau]}{|\grad\varrho|}
	=-\frac{D^2u[\tau,\tau]}{|\grad u|}>0.
	\]

	For the flux, fix an open side and let $x,y$ lie on it. For $0<t<1$, put
	\[
	z=(1-t)x+ty,\qquad b=(1-t)g(x)+tg(y)>0.
	\]
	Apply the concavity of $\sqrt u$ to $x-\eps g(x)\nu$ and
	$y-\eps g(y)\nu$, where $\nu$ is the outward unit normal to the side.
	Dividing by $\sqrt\eps$ and letting $\eps\downarrow0$ gives
	$\sqrt{g(z)b}\ge b>0$, hence $g(z)\ge b$; thus $g$ is concave.
	By Lemma~\ref{corner}, $g$ is positive and analytic on the open side and
	extends continuously to zero at the endpoints. Concavity makes the set of
	maximizers an interval, while analyticity and the endpoint values exclude a
	nontrivial interval; hence $g$ has a unique maximum. Concavity and
	uniqueness imply that $g$ is strictly increasing before its maximum and
	strictly decreasing afterwards. This proves the three claims.
\end{proof}
	
	Write $x_i^*$ for the unique maximizer of $g$ on $e_i$.
	A \emph{fail point} is a point where $g$ attains its maximum
	on the entire boundary. In joint work with R.~Yao~\cite{LiYao}, one of us (Li)
	showed that in a rectangle the fail points are precisely the midpoints
	of the longest sides. In our work on triangles~\cite{LXYY} we located the fail
	points on the longest sides and proved that $g^2$ has a unique,
	nondegenerate critical point on each open side. Lemma~\ref{strict} gives uniqueness on every
	side of a convex polygon. For the coordinates below, strict
	monotonicity on either side of the maximum suffices.
	
	Nondegeneracy also extends to convex polygons. We combine the
	reflection argument from our work~\cite{LXYY} with the strict concavity
	of $\sqrt u$. Take $x_i^*$ as the origin, with $e_i$ on $y=0$
	and $P$ in $y>0$. The harmonic function $v=u_x$ vanishes on
	the side and extends harmonically by odd reflection. Since
	$v_y(x,0)=g'(x)$ and $g$ is nonconstant with $g'(0)=0$,
	we have $v\not\equiv0$ and $\nabla v(0,0)=0$.
	In polar coordinates its leading term is
	\[
	v(r,\phi)=a r^k\sin(k\phi)+O(r^{k+1}),\qquad a\ne0,\quad k\ge2.
	\]
	On $y=\varepsilon>0$, the values at $x=\varepsilon\cot\phi_j$,
	where $\phi_j=(j+1/2)\pi/k$ for $j=0,\ldots,k-1$, alternate
	in sign for small $\varepsilon$. But $v=2\sqrt u\,(\sqrt u)_x$
	changes sign at most once along each horizontal chord.
	Thus $k=2$. At the maximum, $g''(0)=v_{xy}(0,0)=2a$ is therefore
	strictly negative. Since $g(0)>0$,
	the maximum of $g^2$ is nondegenerate as well.
	
	\subsection{Normal angle and height}\label{coords}
	\leavevmode Let $J$ denote counterclockwise rotation through $\pi/2$ and
	$\tang_i=Jn_i$ the positively oriented unit tangent to $e_i$.
	In \cite[(3.7)]{LXYY} we showed that in a triangle the interior
	nodal line of $\partial_{\tang_i}u$ joins the maximizer $x_i^*$ of
	$g$ on $e_i$ to the opposite vertex. Away from $c$, the condition
	$\partial_{\tang_i}u=0$ means that $-\grad u/|\grad u|=\pm n_i$.
	Thus the outward normal to the level curve of $u$ is constant
	on each of the two branches separated by $c$. Allowing the
	direction of differentiation to vary suggests using the angle
	$\theta=\arg(-\grad u)\in\T=\R/(2\pi\mathbb Z)$ as a coordinate.
	
	By Lemma~\ref{strict}, $\theta$ parametrizes each regular level
	curve, but $(\theta,u)$ assigns the same coordinates to every
	point of an open side. We seek a coordinate orthogonal to $\theta$ that retains the
	variation of $|\grad u|$ along the side.
	
	Consider first a planar solution of $-\Delta \varphi=f(\varphi)$ and put
	$\mathcal P_\varphi=|\grad \varphi|^2/2+F(\varphi)$, where $F'=f$. At a regular point
	write $q=|\grad \varphi|$, $n(\theta)=(\cos\theta,\sin\theta)=-\grad \varphi/q$
	and $\tang=Jn$. We use components in the frame $(n,\tang)$,
	so $\varphi_{nt}=D^2\varphi[n,\tang]$ and $\varphi_{tt}=D^2\varphi[\tang,\tang]$.
	In our work on the Liouville equation
	\cite[Lemma~6.2, (6.7), and Remark~6.3]{GLWX} we used
	$\grad\mathcal P_\varphi\cdot(\grad \varphi/q)=-q \varphi_{tt}$ to show that
	$\mathcal P_\varphi$ is nondecreasing along gradient trajectories when
	the superlevel sets are convex. To see the full gradient identity,
	differentiate $\grad \varphi=-qn$ and use $\varphi_{nn}+\varphi_{tt}=-f(\varphi)$ to obtain
	\[
	\grad\theta=-q^{-1}(\varphi_{nt},\varphi_{tt}),\qquad
	\grad\mathcal P_\varphi=q(\varphi_{tt},-\varphi_{nt})=q^2J\grad\theta.
	\]
	
	For a steady planar incompressible Euler flow with velocity
	$v=(v_1,v_2)$ and pressure $p$, let
	$\beta=\arg v$ locally where $v\ne0$ and write $\grad^\perp=J\grad$.
	The pressure identity obtained by one of us (Gui) with C.~Xie
	and H.~Xu~\cite[Section~1.3]{GXX} reads
	\[
	\grad^\perp p=v_1\grad v_2-v_2\grad v_1=|v|^2\grad\beta .
	\]
	Hamel and Nadirashvili \cite{HN} had earlier used the equation
	$\divergence(|v|^2\grad\beta)=0$ for flows without stagnation points.
	Our classification in \cite[Corollary~1.4(ii) of the preprint]{GXX}
	implies, in particular, that a bounded entire solution of
	$\Delta \varphi=\varphi^3-\varphi$ in $\R^2$ is one-dimensional if the directions of
	its nonzero gradients omit a point of $\mathbb S^1$.
	In joint work with C.~Xie and H.~Xu, two of us (Gui and Li)
	used the orthogonality of regular pressure and direction levels to
	integrate the total curvature along either family~\cite[Section~1.2.2 and Remark~1.6]{GLXX}.
	
	For $-\Delta \varphi=f(\varphi)$, the velocity $v=J\grad \varphi$ satisfies
	$(v\cdot\grad)v=\grad\mathcal P_\varphi$. We may therefore take
	$p=-\mathcal P_\varphi$, while $\beta=\theta-\pi/2$ modulo $2\pi$.
	This suggests using the two level families together as coordinates.
	In fact, the total curvature density $|v|^2|\grad\beta|^2$ in our work
	\cite{GXX,GLXX} is precisely the Jacobian of $(\theta,\mathcal P_\varphi)$.
	
	For the torsion function $u=u_\Omega$ of any bounded convex planar domain $\Omega$, set
	$g=|\grad u|$, $s=u+g^2/2$ and $\tau=u(c)$, where $c$ is the unique
	maximizer. The interior argument of Lemma~\ref{strict} applies unchanged,
	since comparison with a strip at each supporting line gives continuity
	up to the boundary. Thus $u_{tt}<0$ away from $c$, so
	\[
	\grad s\cdot\grad u=-g^2u_{tt}>0,\qquad
	\det D(\theta,s)=g^2|\grad\theta|^2>0.
	\]
	The first identity gives strict increase of $s$ along the gradient
	trajectories of $u$. These trajectories need not have constant
	normal angle. To prove global injectivity we follow curves of
	constant $\theta$.
	
	Fix $\theta$. For each $0<z<\tau$ there is a unique point $Y(z)$
	maximizing $x\cdot n(\theta)$ on $\{u\ge z\}$. It depends smoothly on
	$z$ by the positive curvature of the level curve. Since $\theta$ is
	fixed and $u(Y(z))=z$, we have $Y'(z)\parallel\grad s$ and
	$n\cdot Y'(z)=-1/g$. Hence
	\[
	\frac{\dd}{\dd z}s(Y(z))
	=-\frac{|\grad s|^2}{g\,n\cdot\grad s}
	=-\frac{u_{tt}^2+u_{nt}^2}{u_{tt}}>0.
	\]
	Consequently $(\theta,s)$ determines $Y(z)$ uniquely. As $z\uparrow\tau$,
	$Y(z)\to c$ and $s(Y(z))\to\tau$. In particular, the torsion function and its $P$-function
	attain their maxima at the same unique interior point $c$.
	Indeed, the strict monotonicity just proved gives
	\[
	u(x)<s(x)=u(x)+\frac12|\nabla u(x)|^2
	<u(c)=s(c)=\tau
	\qquad \text{for every }x\in\Omega\setminus\{c\}.
	\]
	Geometrically, all curves of constant normal angle
	terminate at the same point $c$ and reach the same
	height $\tau$. This common endpoint will play an
	important role in the integral identities of
	Section~5.2.
	
\begin{figure}[htbp]
		\centering
		\begin{tikzpicture}[x=1cm,y=1cm,>=Latex,font=\small,
			guide/.style={densely dashed,black!55,line width=0.45pt},
			profileline/.style={line width=1.05pt,black!85}]
			\draw[->] (0,0)--(5.45,0) node[right] {$\sigma$};
			\draw[->] (0,0)--(0,3.08) node[above] {$g^2/2$};
			\draw[guide] (0,2.16) node[left] {$s_i^{\max}$}--(2.4,2.16);
			\draw[guide] (0,1.215) node[left] {$s$}--(4.8,1.215);
			\draw[profileline] plot[domain=0:4.8,samples=91] (\x,{2.16*(1-((\x-2.4)/2.4)^2)^2});
			\foreach \u/\lab in {1.2/{\sigma_-},3.6/{\sigma_+}}{
				\draw[guide] (\u,0) node[below] {$\lab$}--(\u,1.215);
				\fill (\u,1.215) circle (1.65pt);}
			\draw[<->] (1.2,0.61)--(3.6,0.61) node[midway,fill=white,inner sep=1.5pt] {$\textcolor{blue}{L_i}(s)$};
			\node[below left] at (0,0) {$0$};
			\node[below] at (4.8,0) {$\ell_i$};
			\begin{scope}[xshift=7.1cm]
				\draw[->] (0,0)--(5.35,0) node[right] {$\theta$};
				\draw[->] (0,0)--(0,3.08) node[above] {$s$};
				\draw (0,2.72) node[left] {$\tau$}--(5.05,2.72);
				\draw[guide] (0,2.16) node[left] {$s_i^{\max}$}--(2.6,2.16);
				\draw[guide] (0,1.215) node[left] {$s$}--(5.05,1.215);
				\foreach \u/\height/\lab in {0.47/1.68/{i-1},2.6/2.16/{i},4.62/1.88/{i+1}}{
					\draw[profileline] (\u,0) node[below] {$\theta_{\lab}$}--(\u,\height);
					\fill (\u,\height) circle (1.55pt);}
				\draw[->] (1.14,1.215)--(2.47,1.215) node[midway,above] {$\sigma_-$};
				\draw[->] (4.04,1.215)--(2.73,1.215) node[midway,above] {$\sigma_+$};
			\end{scope}
		\end{tikzpicture}
		\caption{A side and its slit, shown schematically. At height $0<s<s_i^{\max}$
			the points $\sigma_-<\sigma_+$ correspond to the left and right traces
			at $\theta_i$. Their separation is the jump of $k_\theta$.}
		\label{fig:slit}
	\end{figure}
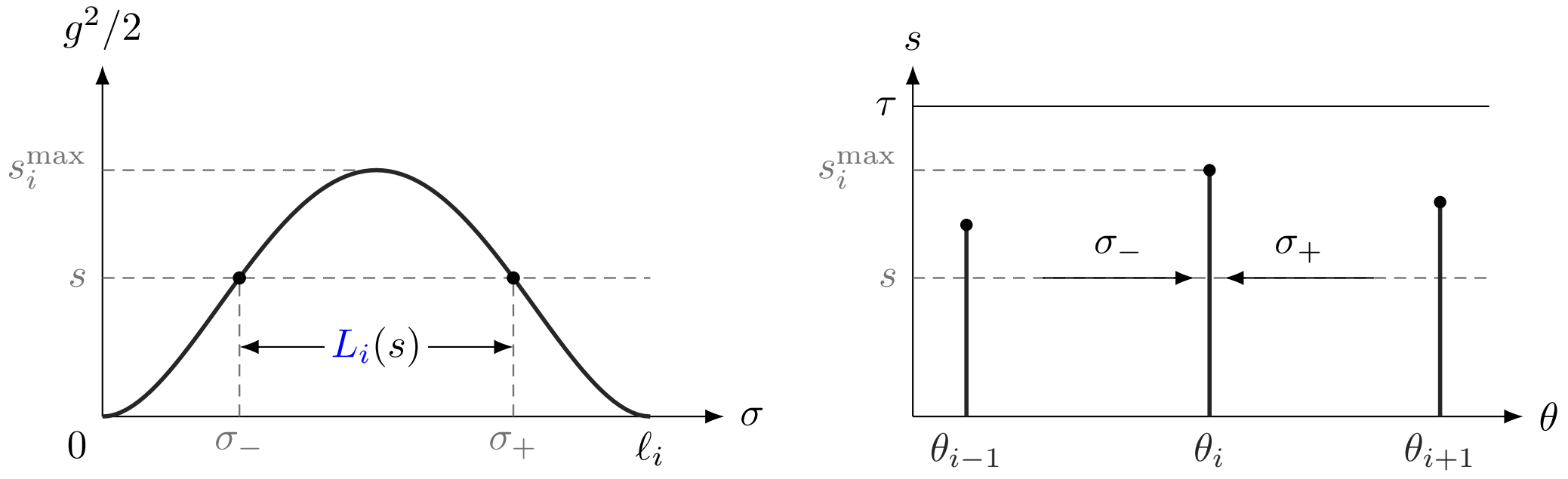

	We now return to the polygon $P$. Write $n_i=n(\theta_i)$, with
	$\theta_{i+1}-\theta_i=\alpha_i$ and $\theta_{N+1}=\theta_1+2\pi$
	on a cyclic lift. We call the $\theta_i$ the \emph{nodes} and
	the intervals $(\theta_i,\theta_{i+1})$ the \emph{gaps}. Set
	\[
	h(\theta)=\max_{x\in\overline P}x\cdot n(\theta),\qquad
	h_i=h(\theta_i),\qquad s_i^{\max}=\max_{e_i}g^2/2 .
	\]
	On $e_i$ the height $s=g^2/2$ increases to $s_i^{\max}$ and then decreases
	to zero by Lemma~\ref{strict}. Thus for $0<s<s_i^{\max}$ the equation
	$g^2/2=s$ has two solutions $\sigma_-<\sigma_+$ on $e_i$
	(Figure~\ref{fig:slit}).
	
\begin{figure}[htbp]
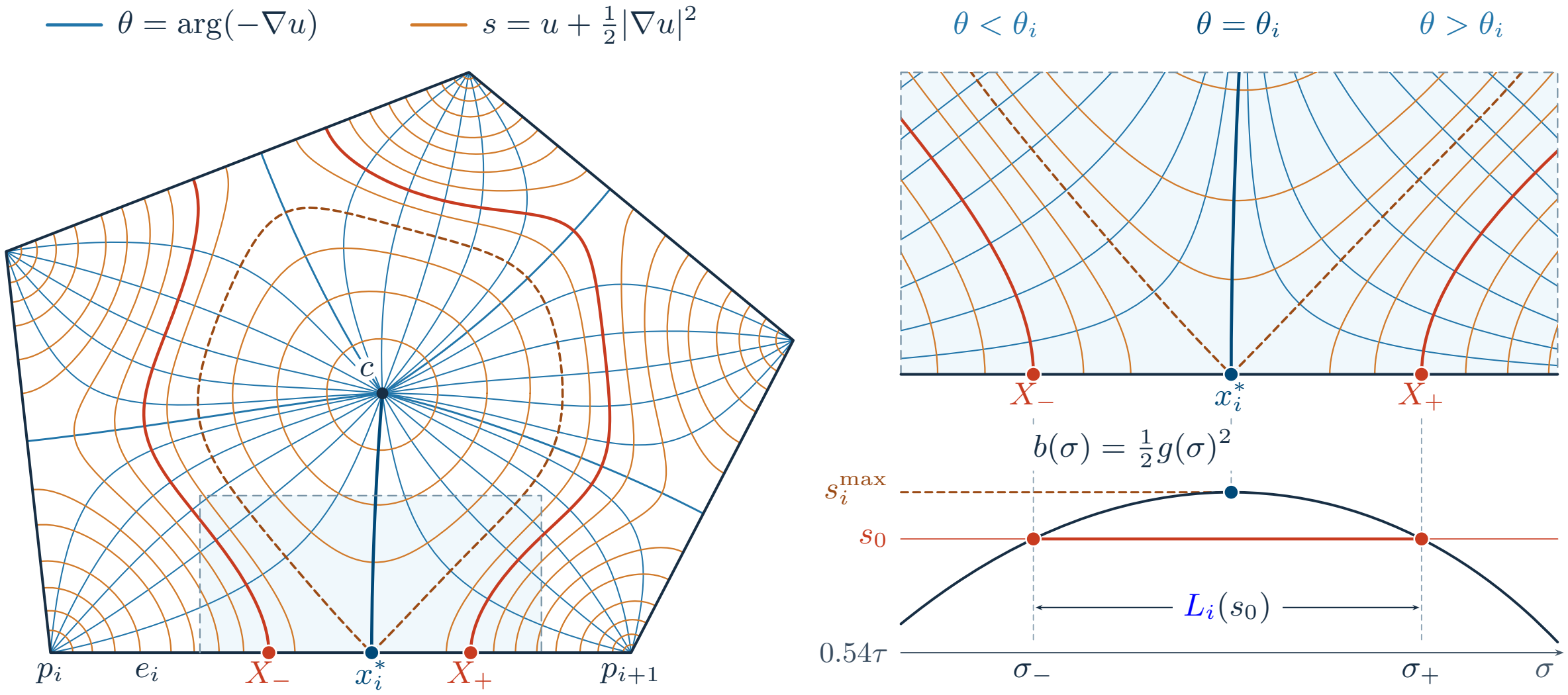

		\centering
		\definecolor{gridInk}{HTML}{172E44}
		\definecolor{gridBlue}{HTML}{2276AA}
		\definecolor{gridGold}{HTML}{D17A2A}
		\definecolor{gridFocus}{HTML}{004978}
		\definecolor{gridLevel}{HTML}{C83B20}
		\definecolor{gridTip}{HTML}{9B4B15}
		\definecolor{gridFrame}{HTML}{7893A5}
		\definecolor{gridTint}{HTML}{F0F8FC}

		\caption{The orthogonal $(\theta,s)$-coordinates on an irregular convex pentagon.
			The blue curves have constant normal angle $\theta=\arg(-\nabla u)$ and the gold
			curves constant height $s=u+\tfrac12|\nabla u|^2$.
			The point $x_i^*$ corresponding to the tip of the slit over $e_i$
			is the unique maximizer of $g^2/2$ on $e_i$.
			The inset magnifies the box near $e_i$, showing the two traces $X_-$ and $X_+$ of a
			fixed height $s<s_i^{\max}$ on the two banks of the slit.}
		\label{fig:grid}
	\end{figure}

	The upper bound $s\le\tau$ is the classical gradient estimate
	of Payne \cite{Payne} for smooth convex domains, extended to
	nonsmooth convex domains by Philippin and Safoui \cite{PSaf}.
	The strict increase of $s(Y(z))$ recovers this bound in the interior.
	We next identify the image of the polygon and the traces on each
	slit; Figure~\ref{fig:grid} shows the coordinate net on an
	irregular pentagon.
	
	\begin{proposition}\label{chart}
		Let $u$ be the torsion function of a bounded open convex polygon
		$P\subset\R^2$, let $c$ be its unique maximizer, and set
		$\tau=u(c)$ and $g=|\grad u|$. For $\theta\in\T=\R/(2\pi\mathbb Z)$,
		write $n(\theta)=(\cos\theta,\sin\theta)$ and $\tang(\theta)=n'(\theta)$.
		For each side $e_i$, let $n(\theta_i)$ be its outward unit normal and set
		$s_i^{\max}=\max_{e_i}g^2/2$.
		The map $x\mapsto(\theta,s)$ defined by
		$n(\theta)=-\grad u/g$ and $s=u+g^2/2$ is a diffeomorphism from
		$P\setminus\{c\}$ onto
		\[
		\left(\T\times(0,\tau)\right)\setminus
		\bigcup_i\{\theta_i\}\times(0,s_i^{\max}].
		\]
		Write $X=X(\theta,s)$ for the inverse, evaluate $g$ at $X$, and set
		$k=X\cdot n-g$. Then
		\begin{equation}\label{ks}
			k_s=-1/g,\qquad k_\theta=X\cdot\tang,\qquad X-gn=kn+k_\theta\tang .
		\end{equation}
		We call the removed segments $\{\theta_i\}\times(0,s_i^{\max}]$ the slits.
		Let $h(\theta)=\max_{x\in\overline P}x\cdot n(\theta)$ and
		$h_i=h(\theta_i)$. The continuous extensions of $k$ to $s=0$ and to the
		$i$th slit are respectively $h$ and $h_i-\sqrt{2s}$.
		Write $[b]_i=b(\theta_i+)-b(\theta_i-)$ for the jump of an angular
		function at node $i$. For $0<s<\tau$, let $L_i(s)$ be the length of
		the part of $e_i$ at height at least $s$. Then
		\begin{equation}\label{slit}
			[k_\theta]_i(s)=L_i(s):=|\{x\in e_i:g(x)^2/2\geq s\}|.
		\end{equation}
	\end{proposition}
	
\begin{proof}
Since $\rho=-\sqrt u$ is strictly convex, $\rho<0$ in $P$, and $\rho=0$ on $\partial P$, its unique critical point is the interior minimum $c$. As $u=\rho^2$ and $\rho<0$, $\grad u=2\rho\grad\rho\neq0$ on $P\setminus\{c\}$. Thus $(\theta,s)$ is smooth there, and since $\det D(\theta,s)=g^2|\grad\theta|^2>0$, the inverse function theorem makes it a local diffeomorphism. It remains to determine the image and the boundary values.

Fix $\theta\in\T$ and $0<z<\tau$. By Lemma~\ref{strict}, $\{u\ge z\}$ is compact and strictly convex, so the maximizer $Y(z)$ of $x\cdot n(\theta)$ on this set is unique; positive curvature of the level curves makes $Y(z)$ smooth in $z$. At $Y(z)$ we have $\grad u=-g\,n(\theta)$ and $u(Y(z))=z$. Differentiating $s(Y(z))$ as in Section~\ref{coords} gives
\[
\frac{\dd}{\dd z}s(Y(z))=-\frac{u_{tt}^2+u_{nt}^2}{u_{tt}}>0,
\]
and $s(Y(z))\to\tau$ as $z\uparrow\tau$.

Let $z_k\downarrow0$ and, after passing to a subsequence, $Y(z_k)\to y\in\overline P$. Since $\{u\ge z_k\}$ exhaust $P$, $y$ maximizes $x\cdot n(\theta)$ on $\overline P$; hence $y$ lies in the supporting face with normal $n(\theta)$. If $\theta$ is not a node, this face is a single vertex, where $g=0$, so $s(Y(z_k))\to0$. Suppose $\theta=\theta_i$, so the face is $e_i$, and set $d_k=h_i-Y(z_k)\cdot n_i$. For $a$ in the relative interior of $e_i$, Taylor's formula in the inward normal direction gives
\[
u(a-tn_i)=-\int_0^t \grad u(a-sn_i)\cdot n_i\dd s
=tg(a)+o(t)\qquad(t\downarrow0).
\]
Maximality of $Y(z_k)$ gives $d_k\le z_k/g(a)+o(z_k)$. If $y$ were a vertex of $e_i$, moving from $Y(z_k)$ along $n_i$ to the boundary would give a segment of length at most $d_k=O(z_k)$ near that vertex, where $|\grad u|\to0$ by Lemma~\ref{corner}; but $u$ changes by $z_k$ over this segment, impossible. Hence $y$ is interior to $e_i$. For large $k$, the projection $a_k$ of $Y(z_k)$ onto the supporting line of $e_i$ lies in $e_i$, and $Y(z_k)=a_k-d_kn_i$. By the mean value theorem, $z_k/d_k$ is the inward directional derivative at some point tending to $y$, so $z_k/d_k\to g(y)$; together with $d_k\le z_k/g(a)+o(z_k)$ this gives $g(y)\ge g(a)$ for all $a\in e_i$. Thus $y=x_i^*$ by Lemma~\ref{strict}, and $s(Y(z_k))\to s_i^{\max}$. Since $Y(z)\neq c$ for $0<z<\tau$ and $s<\tau$ on $P\setminus\{c\}$, we have $s(Y(z))<\tau$, while $s(Y(z))>s_i^{\max}$ for $z>0$; hence $s_i^{\max}<\tau$.

For fixed $\theta$, $z\mapsto s(Y(z))$ is continuous and strictly increasing, with range $(0,\tau)$ if $\theta$ is not a node and $(s_i^{\max},\tau)$ if $\theta=\theta_i$. Conversely, for $x\in P\setminus\{c\}$ put $z=u(x)$, $\theta=\theta(x)$, and $s=s(x)$. Strict convexity of $\{u\ge z\}$ and $\grad u(x)=-g(x)n(\theta)$ make $x$ the unique maximizer of $y\cdot n(\theta)$ on $\{u\ge z\}$, so $x=Y(z)$. For fixed $\theta$, strict monotonicity determines $z$ uniquely from $s$; hence every point of the stated cylinder has a unique preimage $X(\theta,s)=Y(z)$. The omitted values $0<s\le s_i^{\max}$ at the nodes are precisely the slits. Together with the local diffeomorphism property, this proves that $(\theta,s)$ is a diffeomorphism onto the stated set.

Recall that $k=X\cdot n-g$. Since $\grad u=-gn(\theta)$, we have $\dd u=-g\,n\cdot\dd X$, and $s=u+g^2/2$ gives $\dd s=\dd u+g\dd g$. Differentiating $k$, with $\dd n=\tang\dd\theta$ and $n\cdot\dd X=-\dd u/g$, yields
\[
\dd k=n\cdot\dd X+X\cdot\tang\dd\theta-\frac{\dd s-\dd u}{g}
=-\frac1g\dd s+X\cdot\tang\dd\theta .
\]
Thus $k_s=-1/g$ and $k_\theta=X\cdot\tang$. Decomposing $X$ in the frame $(n,\tang)$ gives $X=(k+g)n+k_\theta\tang$, i.e.\ $X-gn=kn+k_\theta\tang$, proving \eqref{ks}.

As $s\downarrow0$, the inverse tends to the supporting vertex, or to an endpoint of $e_i$ when $\theta\to\theta_i$ through the adjacent gaps. There $g=0$ and $X\cdot n=h(\theta)$; since $h$ is continuous, $k(\theta,0)=h(\theta)$. Now fix $0<s\le s_i^{\max}$ and let $\theta\to\theta_i$ through the adjacent gaps. Any limit point $y$ of $X(\theta,s)$ belongs to $\overline P$ and satisfies $u(y)+g(y)^2/2=s$. If $y$ were interior, it would be a point of $P\setminus\{c\}$ with angle $\theta_i$ and height $s\le s_i^{\max}$, contradicting the description of the image. Hence $y\in\partial P$, so $u(y)=0$ and $g(y)=\sqrt{2s}$. Since $s>0$, $y$ is not a vertex; it lies in the relative interior of some side $e_j$. Continuity of $\grad u$ gives $-\grad u/g\to n_j$, while the definition of $X$ gives $-\grad u(X(\theta,s))/g=n(\theta)\to n_i$; distinct side normals force $j=i$, so $y\in e_i$. Therefore
\[
k(\theta,s)\longrightarrow X\cdot n_i-g=h_i-\sqrt{2s}.
\]
At $s=s_i^{\max}$ the two banks meet at the tip $x_i^*$; for $s>s_i^{\max}$ there is no slit and $k$ is smooth across $\theta_i$.

Finally, we compute the jump of $k_\theta$. Parametrize $e_i$ by arclength $\sigma$ from $p_i$, so $X\cdot\tang_i=p_i\cdot\tang_i+\sigma$ on $e_i$. In coordinates $(\sigma,y)$ along the side and inward, $u=0$ and $-\Delta u=1$ give $u_{\sigma\sigma}=0$, $u_{\sigma y}=g_\sigma$, and $u_{yy}=-1$. Differentiating $\theta=\arg(-\grad u)$ in $y$ yields $\partial_y\theta=-g_\sigma/g$, hence $\partial_\nu\theta=g_\sigma/g$. Consequently, moving inward decreases $\theta$ where $g_\sigma>0$ and increases it where $g_\sigma<0$. For $0<s<s_i^{\max}$, let $\sigma_-<\sigma_+$ be the two solutions of $g(\sigma)^2/2=s$; by Lemma~\ref{strict}, $\sigma_-$ lies on the increasing branch and $\sigma_+$ on the decreasing branch. Thus the trace of $X(\theta,s)$ as $\theta\to\theta_i^-$ is at $\sigma_-$, and as $\theta\to\theta_i^+$ it is at $\sigma_+$. Since $k_\theta=X\cdot\tang_i$, we get
\[
[k_\theta]_i(s)=\sigma_+-\sigma_-.
\]
The interval between $\sigma_-$ and $\sigma_+$ is exactly $\{x\in e_i:g(x)^2/2\ge s\}$, so its length is $L_i(s)$. Hence $[k_\theta]_i(s)=L_i(s)$ for $0<s<s_i^{\max}$; the jump is zero at $s=s_i^{\max}$ and above the tip, where $L_i(s)=0$. This proves \eqref{slit}.
\end{proof}
	
	Since $X(\theta_i,s)\to x_i^*$ as $s\downarrow s_i^{\max}
	=g(x_i^*)^2/2$, the fail points correspond precisely to the tallest
	slits. Writing $b=g^2/2$ on $e_i$, Taylor's formula at the nondegenerate
	maximum gives the separation of the two traces near the tip,
	\[
	L_i(s)\sim 2\sqrt{\frac{2(s_i^{\max}-s)}{-b''(x_i^*)}}
	\qquad\text{as }s\uparrow s_i^{\max},
	\]
	where primes denote arclength derivatives.
	
	The vertical segment above the tip represents the branch of
	$\{\partial_{\tang_i}u=0\}$ joining $x_i^*$ to $c$ on which
	$-\grad u$ points in the direction $n_i$. Since $D^2u(c)$ is
	invertible, the nodal line continues smoothly through $c$ along
	the branch with angle $\theta_i+\pi$. In a triangle this branch
	ends at the opposite vertex, recovering the nodal curve we
	found in~\cite{LXYY}.
	
	\section{Second variation with fixed normals}\label{supportvar}
	Fix the directions of the supporting lines. We will show that at
	a balanced polygon every area-preserving support variation other
	than a translation has strictly negative second variation along
	the area constraint. We first work at arbitrary area and write
	\[
	m_i=\int_{e_i}g^2\dd\sigma,\qquad M=2m=2T/A.
	\]
	In this notation balance means $m_i=M\ell_i$ for each $i$.
	We use $h$ for the vector $(h_i)_i$ and $h(\theta)$ for the support function.
	
	In the language of the Minkowski problem for torsional rigidity
	\cite{CF}, balance reads
	$\sum_i m_i\delta_{n_i}=M\sum_i\ell_i\delta_{n_i}$.
	Here the measure on the left uses $-\Delta u=1$ and is one fourth
	of the measure in \cite{CF}, where the source is $2$. Whereas
	Colesanti and Fimiani prescribe the entire torsional rigidity measure,
	in Theorem~\ref{fixednormal} only its support is prescribed, and the
	masses must be found together with the polygon.
	
	The two measures in the balance condition arise from the first
	variations of $T$ and $A$ with respect to the support numbers,
	as \eqref{supportfirst} shows. With Song and Xu~\cite{HSX}, one of us (Huang) derived
	Hadamard formulas and posed Minkowski problems for $p$-torsion and
	the first $p$-eigenvalue. With Lutwak, D.~Yang and G.~Zhang~\cite{HLYZ},
	he obtained the dual curvature measures by varying the dual
	quermassintegrals.
	
	\subsection{Support numbers and area}\label{supportnumbers}
	Intersecting successive lines $x\cdot n_i=h_i$ gives the vertices linearly in
	$h$. Let $\ell=(\ell_i)_i$ be the vector of signed side lengths.
	Subtracting the tangential coordinates of the endpoints of $e_i$
	gives $\ell=Lh$, where the symmetric matrix $L$ acts on
	$f=(f_i)\in\R^N$ by
	\[
	(Lf)_i=\frac{f_{i-1}-f_i\cos\alpha_{i-1}}{\sin\alpha_{i-1}}
	+\frac{f_{i+1}-f_i\cos\alpha_i}{\sin\alpha_i}.
	\]
	Summing signed triangle areas gives $A=\tfrac12 h^{\mathsf T}Lh$.
	The open cone $Lh>0$ contains
	$\mathbf 1$ and parametrizes genuine polygons. Indeed the closed
	walk with positive lengths turns once, so its projection on each
	inward normal increases and then decreases to its starting value.
	Every nonincident vertex is therefore strictly inside the supporting
	half-plane.
	
	For each $f$ let $q_f$ denote the continuous function on $\T$
	with values $f_i$ at the nodes $\theta_i$ and $q_f''+q_f=0$
	in each gap. On a gap written as $(0,\alpha)$, with endpoint values
	$a,b$, this gives $q_f(\theta)=(a\sin(\alpha-\theta)+b\sin\theta)/\sin\alpha$.
	We call $q_f$ the sine interpolant of the nodal values $f_i$.
	Write $E(q,r)=\int_{\T}(q'r'-qr)\dd\theta$.
	The contribution of this gap to $E(q_f,q_f)$ is
	\begin{equation}\label{sine}
		\cot\alpha\,(a^2+b^2)-2\csc\alpha\,ab ,
	\end{equation}
	as is seen by evaluating $[q_f q_f']$ at its endpoints.
	
	Summing over all gaps gives
	\[
	-E(q_f,q_f)=\sum_i
	\frac{2 f_i f_{i+1}-(f_i^2+f_{i+1}^2)\cos\alpha_i}{\sin\alpha_i}
	= f^{\mathsf T}Lf .
	\]
	By Izmestiev \cite[Theorem~3 and (7)]{Izm}, $L$ has one positive, two
	zero and $N-3$ negative eigenvalues. The matrix is the same after
	shifting the gap indices, with $0<\alpha_i<\pi$ and total angle
	$2\pi$. Translations $(a\cdot n_i)_i$ span the kernel. Since
	$h^{\mathsf T}Lh=2A>0$, $-L$ is positive definite modulo translations
	on $\ell\cdot f=h^{\mathsf T}Lf=0$.
	
	Interpolation in the cone followed by normalization gives
	connectedness at fixed normals. The line intersections depend
	analytically on $(n_1,\alpha,h)$ since $\sin\alpha_i>0$.
	Two translations and one dilation independently vary the vertex
	mean and area, so the implicit function theorem gives analytic
	product charts on $\X$ with $N-3$ free support coordinates.
	
	\subsection{Second derivatives with respect to the support numbers}
	Varying the $i$th support number at speed $f_i$ gives normal velocity
	$f_i$ on $e_i$. By \eqref{had} and the area formula,
	\begin{equation}\label{supportfirst}
		DT[f]=\sum_i m_if_i,\qquad DA[f]=\ell\cdot f .
	\end{equation}
	Thus $M$ is the Lagrange multiplier for area at a balanced polygon.
	
	For a support velocity $f$ let $H_f$ be the unique weakly harmonic function in $H^1(P)$
	whose trace on side $i$ is $g f_i$. At any polygon and for
	support velocities $f,j$ with the normals held fixed, we claim
	that, with $M$ frozen,
	\begin{align}
		Q(f,j)&:=-\tfrac12 D_h^2(T-MA)[f,j]\notag\\
		&=\int_P\grad H_f\cdot\grad H_j
		-\sum_i f_i j_i\int_{e_i}g\dd\sigma +m f^{\mathsf T}L j .
		\label{supportsecond}
	\end{align}
	
	For the Hessian in vertex coordinates see
	\cite[Remark~7.8]{BB} and \cite{Bog}. In \eqref{supportsecond}
	we keep the normals fixed and allow the base polygon to be arbitrary.
	We differentiate the volume formula to avoid differentiating flux
	integrals at moving endpoints. Choose smooth fields $V,U$ with
	$V\cdot n_i=f_i$, $U\cdot n_i=j_i$ in neighborhoods of each
	$e_i$. Near a vertex use the unique constant vector satisfying
	both incident constraints, then interpolate along the side.
	For small $t$, $I+tU$ maps $P$ onto the polygon with supports
	$h+tj$, and $V$ still realizes $f$ there.
	
	Put $P_t=(I+tU)P$ and $u_t=u_{P_t}$. The pullback
	$u_t\circ(I+tU)$ is differentiable in $H^1_0(P)$ by the coefficient
	argument of Proposition~\ref{variation} with Jacobian matrix $I+tDU$.
	Let $\dot u$ be the material derivative, obtained by differentiating
	this pullback at $t=0$. The shape derivative
	$H_j=\dot u-U\cdot\grad u$ belongs to $H^1(P)$ by Lemma~\ref{corner}.
	Indeed the trace is $gj_i$, and for $\phi\in C_c^\infty(P)$
	a change of variables gives
	\[
	0=\left.\frac d{dt}\right|_{t=0}\int_{P_t}u_t\Delta\phi
	=\int_P\big(\dot u\Delta\phi+u\divergence(U\Delta\phi)\big)
	=\int_P H_j\Delta\phi .
	\]
	At a vertex with velocity $b$,
	$H_j+b\cdot\grad u$ is harmonic with zero trace on both rays.
	It belongs to $H^1$ on the truncated sector and is bounded on its
	outer arc by odd reflection across the rays. The weak comparison
	principle therefore applies without a prescribed value at the vertex.
	For $0<\delta<\min(1,\pi/\omega-1)$, comparison of both signs with
	$Cr^{1+\delta}\cos((1+\delta)\phi)$ on a small sector and reflected
	gradient estimates as in Lemma~\ref{corner} give
	\begin{equation}\label{cornerH}
		H_j=-b\cdot\grad u+O(r^{1+\delta}),\qquad
		|\grad H_j|=O(r^{\delta-1}).
	\end{equation}
	
	Write $S(u)=(2u-|\grad u|^2)I+2\grad u\otimes\grad u$.
	Differentiating $DT[f]=\int_P S(u):DV$ gives
	\[
	D_h^2T[f,j]=\int_P S'(u)[H_j]:DV
	+\int_{\partial P}(S(u):DV)\,U\cdot\nu\dd\sigma .
	\]
	Indeed the pulled-back gradient has derivative
	$\grad\dot u-DU^{\mathsf T}\grad u=\grad H_j+D^2u\,U$.
	The transport terms including the Jacobian thus sum to
	$\divergence((S(u):DV)U)$. Since $\Delta H_j=0$,
	$S'(u)[H_j]$ is divergence free. Its traction is
	$2H_j\nu-2g\grad H_j$, while $S(u):DV=-g^2\partial_\sigma V_\tau$
	on each side, where $V_\tau=V\cdot\tang_i$.
	The arc terms vanish by \eqref{cornerH} and Lemma~\ref{corner}.
	Integration by parts therefore yields
	\[
	D_h^2T[f,j]=\sum_i\int_{e_i}
	\big(2gf_i j_i-2gf_i\partial_\nu H_j
	-j_i\partial_\sigma(g^2 V_\tau)\big)\dd\sigma .
	\]
	Here the tangential terms combine by $H_j=gj_i$ on $e_i$.
	The endpoint term vanishes since $g=0$ at the vertices. Green's first identity
	turns $\sum_i\int_{e_i}gf_i\partial_\nu H_j$ into
	$\int_P\grad H_f\cdot\grad H_j$, with corner errors $O(r^{2\delta})$.
	Since $D_h^2A=L$, this proves \eqref{supportsecond}.
	
	\subsection{\texorpdfstring{The second variation in terms of $H_f/g$}{The second variation in terms of Hf/g}}
	The boundary data of $H_f/g$ are constant on each side. Moreover,
	the derivative $\partial_\nu g=1$ on open sides produces exactly
	the boundary term of \eqref{supportsecond} upon integration by parts.
	The only interior zero of $g$ is $c$. For supports $h+tf$, write
	$\tau(t)=\max u_t=u_t(c(t))$. Since $c$ is nondegenerate, $c(t)$ is differentiable,
	so $\tau'(0)=H_f(c)+\grad u(c)\cdot c'(0)=H_f(c)$.
	We first impose $H_f(c)=0$, fixing the maximum value to first order.
	Since $H_h(c)=2\tau$, a dilation removes this restriction in
	Proposition~\ref{stableparallel}.
	
	Put $\psi=H_f/g$. This quotient is bounded. Indeed, $H_f(c)=0$ gives
	$H_f(X)=O(|X-c|)$, while $g\asymp |X-c|$ by nondegeneracy.
	Near a corner $v$ use \eqref{cornerH} and $g\ge c_1 r$. To
	prove this lower bound, tangent disks of radii comparable to $r$ give it on the
	two rays. For the inward bisector direction $b_0$ the harmonic function
	$b_0\cdot\grad u$ equals $g\sin(\omega/2)$ there. Compare it from below on the
	sector with
	\[
	c_2 b_0\cdot(X-v)-C r^\beta\cos(\beta\phi)
	\]
	for $1<\beta<\pi/\omega$, with $\phi$ measured from the bisector, $c_2$
	sufficiently small and $C$ sufficiently large. The first term dominates the
	second uniformly near the vertex. This proves the bound.
	
	The components of $-\grad u=g n(\theta)$ are harmonic, so
	$\Delta g=g|\grad\theta|^2$ away from the center. On open sides $\partial_\nu
	g=1$. Expanding the square gives
	\[
	|\grad H_f|^2
	=g^2\big(|\grad\psi|^2-\psi^2|\grad\theta|^2\big)
	+\divergence(g\psi^2\grad g).
	\]
	On side $i$ the last term contributes $g f_i^2$ to the boundary integral. The
	arcs excised at the center and corners have vanishing fluxes by boundedness of
	$\psi$, the center expansion and Lemma~\ref{corner}. All integrals are finite by
	$g^2|\grad\psi|^2\le2|\grad H_f|^2+2\psi^2|\grad g|^2$
	and $g^2|\grad\theta|^2\le|D^2u|^2$. Combining this identity with
	\eqref{supportsecond} and using the orthogonal coordinates of
	Proposition~\ref{chart}, with $\grad s=g^2J\grad\theta$, gives
	\begin{equation}\label{ratio}
		Q(f,f)=\sum_{\text{gaps}}\iint
		(\psi_\theta^2-\psi^2+g^4\psi_s^2)\dd s\dd\theta
		+m f^{\mathsf T} Lf .
	\end{equation}
	
	\subsection{An estimate on each horizontal slice}
	Below the lowest slit tip, the values of $\psi$ at all side normals
	are prescribed. Above that height the missing values prevent direct
	interpolation. We use harmonicity to prove $E(v,v)\ge0$ for
	$v=\psi(\cdot,s)$ on those slices.
	
	\begin{lemma}\label{layerbound}
		Let $P\subset\R^2$ be a bounded open convex $N$-gon with torsion
		function $u$, and let $c$ be the maximizer of $u$. On each side $e_i$ with outward
		normal $n_i$, write $g=|\grad u|$ and $s_i^{\max}=\max_{e_i}g^2/2$.
		Let $L$ be the matrix mapping support numbers to side lengths at fixed
		normals, as in Section~\ref{supportnumbers}.
		For $f\in\R^N$, let $H_f\in H^1(P)$ be harmonic in $P$ with trace
		$g f_i$ on each $e_i$. If $H_f(c)=0$, then for every
		$0\le b_0\le\min_i s_i^{\max}$,
		\[
		\int_P|\grad H_f|^2-\sum_i f_i^2\int_{e_i}g\dd\sigma
		\ge -b_0 f^{\mathsf T}L f .
		\]
		Equality holds if and only if $f$ is induced by a translation,
		that is, there exists $a\in\R^2$ such that $f_i=a\cdot n_i$ for every $i$.
	\end{lemma}
	\begin{proof}
		By \eqref{ratio} and \eqref{supportsecond} the expression on the left is the
		integral of $\psi_\theta^2-\psi^2+g^4\psi_s^2$ for $\psi=H_f/g$. For almost every $s$, the traces
		of $v=\psi(\cdot,s)$ agree across each slit with $s<s_i^{\max}$, both equalling
		$f_i$, hence $v\in H^1(\T)$. For $0<s<b_0$, $v-q_f$ vanishes at
		every node. On each gap it is $E$-orthogonal to $q_f$ by integration
		by parts, and its energy is nonnegative by the Dirichlet Poincar\'e
		inequality with first eigenvalue $(\pi/\alpha_i)^2>1$. Thus
		$E(v,v)\ge -f^{\mathsf T}Lf$.
		
		For $b_0<s<\tau$ we use the same interpolation argument at new nodes.
		On the component of $\{u+g^2/2>s\}$ containing $c$, the harmonic vector
		$U=(-\grad u,H_f)$ vanishes at $c$ and has boundary values
		$g(n(\theta),v(\theta))$ with $g>0$. Indeed, on $e_i$ such a boundary point
		has $s\le g^2/2\le s_i^{\max}$, so $v(\theta_i)=f_i=H_f/g$.
		Vertices are excluded. Continuity follows from \eqref{cornerH} and reflection.
		The compact convex hull of $(n,v)$ contains $0$, since a strictly separating
		linear functional applied to $U$ would contradict the minimum principle at $c$.
		By Carath\'eodory's theorem we can choose $k$ distinct angles $\beta_j$
		in cyclic order, $2\le k\le4$, and weights $a_j>0$ such that, with $z_j=v(\beta_j)$,
		$\sum_j a_j n(\beta_j)=0$ and $\sum_j a_j z_j=0$.
		
		If $k\ge3$, the normals cannot lie in a closed semicircle, since the first
		identity would force them all to lie at its two endpoints. Hence all gaps
		are less than $\pi$, and the vectors $a_j Jn(\beta_j)$ form a closed convex
		polygon by the projection argument of Section~3.1. Its side lengths are $a_j$,
		so the second identity makes $z$ an area-preserving support velocity.
		Denote its length matrix by $\widetilde L$ and the sine interpolant at the
		$\beta_j$ by $q_z$. Interpolation and Section~3.1 now give
		\[
		E(v,v)\ge E(q_z,q_z)=-z^{\mathsf T}\widetilde L z\ge0 .
		\]
		If $k=2$, the nodes are antipodal, $a_1=a_2$ and $z_2=-z_1$.
		Then $q(\theta)=z_1\cos(\theta-\beta_1)$ interpolates both values.
		Since $q''+q=0$, the Dirichlet Poincar\'e inequality on each semicircle
		gives $E(v,v)=E(v-q,v-q)\ge0$. Integrating the two slice bounds proves the claim.
		
		Equality requires $\psi_s=0$ on each open gap throughout the cylinder. For
		$D=-D^2u(c)>0$, the limit along a fixed angle at the top is
		\[
		\lim_{s\uparrow\tau}\psi(\theta,s)=
		\grad H_f(c)\cdot D^{-1}n(\theta),
		\]
		since $X-c=gD^{-1}n+o(g)$. The traces now give $f_i=a\cdot n_i$ for one $a$.
		Conversely $\psi=a\cdot n$ for a translation, and both sides vanish.
	\end{proof}
	
	\begin{proposition}\label{stableparallel}
		Let $\X$ be the space of labelled convex $N$-gons of unit area and
		zero vertex mean. Suppose $P\in\X$ is balanced, that is, the squared
		normal derivative of its torsion function has the same average on every
		side. Then the restriction of the torsional rigidity $T$ to the
		submanifold of $\X$ with the same outward normals as $P$ has negative
		definite Hessian at $P$.
	\end{proposition}
\begin{proof}
At a balanced polygon, \eqref{supportfirst} gives
\[
DT[f]=\sum_i m_i f_i=\sum_i M\ell_i f_i=M\,DA[f],
\qquad M=2m=2T/A,
\]
for every support velocity $f$. Thus $DT=M\,DA$, so $P$ is a critical point of $T-MA$.

By Lemmas~\ref{corner} and~\ref{strict}, on each side $e_i$ the flux $g$ is positive and concave and vanishes at the endpoints; in particular, $g$ is not constant. Balance gives average $g^2=2m$ on $e_i$, hence
\[
s_i^{\max}=\frac12\max_{e_i}g^2>m\qquad\text{for every }i.
\]
Lemma~\ref{layerbound} with $b_0=m$, together with the definition of $Q$ in \eqref{supportsecond}, therefore yields
\[
Q(f,f)\ge0\qquad\text{whenever }H_f(c)=0,
\]
with equality only when $f$ is induced by a translation.

Next take the support velocity $h=(h_i)_i$ of the dilation $X\mapsto(1+t)X$. Under this dilation $u$ scales by $(1+t)^2$, so
\[
H_h=2u-X\cdot\grad u,\qquad H_h(c)=2\tau>0.
\]
On $e_i$, $u=0$ and $-X\cdot\grad u=g\,X\cdot n_i=gh_i$, so $H_h$ has the required boundary trace $gh_i$ and is the harmonic function from Section~\ref{supportvar}. Since $T$ and $A$ are homogeneous of degrees $4$ and $2$ in the support numbers, Euler's theorem gives $DT[h]=4T$ and $DA[h]=2A$; also
\[
DT(\lambda h)[f]=\lambda^3DT(h)[f],\qquad DA(\lambda h)[f]=\lambda DA(h)[f]
\]
for every $f$. Differentiating in $\lambda$ at $\lambda=1$ gives
\[
D^2T[h,f]=3\,DT[f],\qquad D^2A[h,f]=DA[f].
\]
Using balance and $DA[h]=2A$, we obtain from the definition of $Q$ that
\[
Q(h,f)=-\frac12\bigl(3\,DT[f]-M\,DA[f]\bigr)=-M\,DA[f],
\qquad
Q(h,h)=-M\,DA[h]=-4T.
\]

Now let $DA[f]=0$, and put
\[
d=-\frac{H_f(c)}{2\tau},\qquad \widetilde f=f+d\,h.
\]
Then $H_{\widetilde f}(c)=0$. Lemma~\ref{layerbound} does not require area preservation, so the inequality above applies to $\widetilde f$:
\[
0\le Q(\widetilde f,\widetilde f)
=Q(f,f)+2d\,Q(f,h)+d^2Q(h,h)
=Q(f,f)-4Td^2,
\]
where $Q(f,h)=Q(h,f)=-M\,DA[f]=0$ and $Q(h,h)=-4T$. Thus $Q(f,f)\ge4Td^2\ge0$. A translation gives $Q(f,f)=0$; conversely, $Q(f,f)=0$ forces $d=0$, hence $H_f(c)=0$, and the equality case above makes $f$ a translation.

Finally, $M$ is the Lagrange multiplier for the area constraint and $DA\neq0$. For $DA[f]=0$, take a path $\gamma(t)$ of support vectors with $\gamma(0)=h$, $\gamma'(0)=f$, and constant area. Differentiating the area constraint twice gives $DA[\gamma''(0)]=-D^2A[f,f]$. Since $DT=M\,DA$ at $h$, the second derivative of $T$ along this constrained path is
\[
D^2T[f,f]+DT[\gamma''(0)]
=D^2T[f,f]-M\,D^2A[f,f]
=D^2(T-MA)[f,f]
=-2Q(f,f)\le0,
\]
strictly so unless $f$ is a translation. Centring removes the translation directions, hence the restricted Hessian is negative definite.
\end{proof}
	
	\section{Uniqueness of the balanced polygon}\label{parallel}
	
	We work in $\X$. Proposition~\ref{stableparallel} gives local
	uniqueness at a balanced polygon. To prove global uniqueness we construct a
	flow and show that its basins of attraction form an open partition
	of the connected space with fixed normals.
	
	\subsection{The flow with fixed normals}
	We follow the gradient of $T$ on the normalized family with
	prescribed normals. The metric on its tangent space is
	$(f,j)\mapsto-f^{\mathsf T}Lj$, positive definite by
	Section~\ref{supportvar}. By \eqref{supportfirst} the gradient
	satisfies $-L\dot h=(m_i-2T\ell_i)_i$.
	Since $\dot\ell=L\dot h$, this prescribes the vertex velocity
	$X_\parallel$ by
	\begin{equation}\label{parflow}
		\dot p_{i+1}-\dot p_i=(2T\ell_i-m_i)\tang_i,\qquad
		\sum_i\dot p_i=0 .
	\end{equation}
	
	Translations give $\sum_i m_i n_i=0$, and closure gives $\sum_i\ell_i\tang_i=0$.
	Thus the velocity exists uniquely. It holds each normal fixed and has $L\dot
	h=2T\ell-(m_i)_i$. The coefficients are analytic since $m_i$ are support
	derivatives of $T$. Euler's theorem for homogeneous functions gives $h\cdot(m_i)_i=4T$. Hence
	$DA[X_\parallel]=h^{\mathsf T}L\dot h=0$. For each tangent support vector $f$,
	\begin{equation}\label{parenergy}
		DT[f]=-\dot h^{\mathsf T}Lf,\qquad
		S:=DT[X_\parallel]=-\dot h^{\mathsf T}L\dot h\ge0.
	\end{equation}
	Equality holds exactly at a balanced polygon. The next lemma prevents
	simultaneous collapse of several sides.
	
	\begin{lemma}\label{shortparallel}
		Let $T_0>0$ and let $K$ be a compact subset of
		$\mathcal D=\{\alpha\in(0,\pi)^N:\sum_i\alpha_i=2\pi\}$.
		There exists $\eta>0$ such that the following holds for every convex
		$N$-gon $P$ of unit area and zero vertex mean with torsional rigidity
		$T=T(P)\ge T_0$ and exterior angle vector $\alpha\in K$.
		Let $X_\parallel$ denote the vertex velocity of the fixed-normal flow
\eqref{parflow}. For every $i$ such that $\ell_i\le\eta$, we have
\(
D\ell_i[X_\parallel]\ge \tfrac32 T\ell_i .
\)
	\end{lemma}
	\begin{proof}
		The diameter $D$ is bounded. Indeed projecting onto the normal of a diameter,
		the two triangles with that diameter as base and the respective highest vertices
		on its two sides have total area $D b/2\le1$, where $b$ is the width in the
		projection direction. Strip comparison gives $T_0\le T\le b^2/8$.
		
		Centering now bounds all vertices, and we can pass to limits of the labelled
		vertices and directions. In a convergent sequence the limiting normals remain
		distinct by compactness of $K$. The nonzero limiting edges close up and have
		positive enclosed area. Their successive turns are strictly less than $\pi$,
		since otherwise their tangents lie in a closed semicircle and closure forces
		collinearity. Thus every group of intervening edges shrinking to zero collapses
		at a genuine corner. The two supporting lines of its nearest nonvanishing
		neighbors meet at a point approaching the corner and bound a sector with opening
		uniformly below $\pi$. By Remark~\ref{uniform}, $\sup_{e_i}g\to0$ whenever
		$\ell_i\to0$. Since there are finitely many sides, this limit implies
		$m_i\le (T_0/2)\ell_i$ for all sufficiently short sides. Now use
		\eqref{parflow}.
	\end{proof}
	
	\begin{proof}[Proof of Theorem~\ref{fixednormal}]
		\emph{Convergence and uniqueness.}
		Lemma~\ref{shortparallel} with $T_0=T(P(0))$ gives
		$\ell_i(t)\ge\min\{\ell_i(0),\eta\}$. The diameter bound, centering
		and fixed angles therefore keep the trajectory in a compact subset
		of the normalized space, giving global continuation. Its limit set
		is nonempty and connected as the intersection of nested compact
		connected tail closures. By continuous dependence, $T$ is constant
		there along forward trajectories, so every limit point is balanced
		by \eqref{parenergy}.
		
		By Proposition~\ref{stableparallel} these equilibria are isolated
		strict local maxima. Thus each trajectory converges to one of them.
		A sufficiently small closed coordinate ball around an equilibrium
		contains no other equilibrium, and its boundary has strictly lower
		$T$. Initial points sufficiently close to the center cannot exit
		by monotonicity. Continuous dependence then makes the entire basin
		open. Connectedness leaves only one basin. Strict increase away
		from its equilibrium gives
		\begin{equation}\label{fibremax}
			T(P)\le\TT(\alpha),\qquad
			T(P)=\TT(\alpha)\ \Longleftrightarrow\
			P=\widehat P(\alpha,n_1)
		\end{equation}
		on $\X$, since $T$ increases strictly along nonconstant trajectories. For $N=3$ the connected zero-dimensional
		normalized space at fixed normals is a point, with the same conclusions.
		
		\emph{Dependence on the normals.}
		In the product charts of Section~\ref{supportvar}, balance is
		vanishing of the $N-3$ free support derivatives, since $DT-MDA$
		already annihilates translations and dilations. The invertible
		restricted Hessian and the analytic implicit function theorem give
		local analytic representatives, which agree by uniqueness. Rotation
		invariance removes $n_1$ from their torsion. Hence every normalized
		velocity $Z$ at a balanced polygon satisfies
		\begin{equation}\label{envelope}
			DT[Z]=D\TT(\alpha)[D\alpha[Z]] .
		\end{equation}
		Indeed, subtract from $Z$ the derivative of $\widehat P(\alpha,n_1)$
		with the same variations of $\alpha$ and $n_1$. The difference
		preserves the normals and hence annihilates $DT$ at a balanced polygon.
		Every $V$ with $\sum_i V_i=0$ arises by differentiating
		$\widehat P(\alpha+tV,n_1)$ at $t=0$. Thus stationarity is
		equivalent to balance and $D\TT=0$.
		
		The regular polygon is balanced, so uniqueness gives $\TT(\alpha^*)=T(R_N)$.
	\end{proof}
	
	\section{The angular derivative and the rigidity theorem}\label{dagraph}
	
	Let $P$ be balanced, of arbitrary area. To differentiate $\TT$ with respect to the exterior angles we seek a potential whose increments along the sides
	are the centered first moments.
	
	\subsection{The Airy stress function and the centered first moments}
	We use the Airy stress function representation
	(see Geymonat and Krasucki \cite{GK}). In our work on Robin torsion~\cite[(2.2) and Lemma~2.2]{LY}
	we introduced a stress tensor and normalized its Airy potential.
	In that notation the stress $\Sigma$ in \eqref{stress} is
	$-2\mathrm T(u)-2mI$. Here balance determines the normalization
	at the vertices. The increments of the potential along the sides
	then give the centered first moments.
	
	For the stress $\Sigma$ in \eqref{stress}, the rows of
	$-J^{\mathsf T}\Sigma J$ are curl free because
	$\divergence\Sigma=0$. Since $P$ is simply connected, the Poincar\'e
	lemma gives a potential for each row. By symmetry these potentials
	form a curl-free vector field. A second application gives $W$ with $D^2W=-J^{\mathsf T}\Sigma J$.
	Put $\mathbf p=-\grad u$ and $\mathbf D=\grad W/2$. Since
	$s=u+|\mathbf p|^2/2$, the Jacobian of $\mathbf D$ satisfies
	\begin{equation}\label{airy}
		\nabla\mathbf D=(m-s)I+\mathbf p\otimes \mathbf p.
	\end{equation}
	Here we used $(J^{\mathsf T}\mathbf p)\otimes(J^{\mathsf T}\mathbf p)=|\mathbf p|^2I-\mathbf p\otimes \mathbf p$.
	By Lemma~\ref{corner} the Hessian extends continuously to $\overline P$,
	and so do $W$ and its gradient.
	
	Since $\Sigma n_i=(g^2-2m)n_i$ and $\tang_i=Jn_i$, we have
	$\partial_\sigma\grad W=(2m-g^2)\tang_i$ on $e_i$.
	Balance therefore makes $\grad W$ the same at the two endpoints of
	every side. Subtracting an affine function, we arrange that $\grad W$
	vanishes at all vertices. In particular $W_\nu=0$ on each side.
	Integrating $W_{\sigma\sigma}=2m-g^2$ by parts against
	$\sigma-\ell_i/2$ now gives
	\[
	W(p_{i+1})-W(p_i)=\int_{e_i}(\sigma-\ell_i/2)(g^2-2m)\dd\sigma.
	\]
	
	Given exterior angle velocities $V_i$ with $\sum_i V_i=0$,
	choose angular velocities satisfying $\dot\theta_{i+1}-\dot\theta_i=V_i$.
	For a point $x$ moving with velocity $v$ on the moving line
	$x\cdot n_i=h_i$, differentiation gives
	$v\cdot n_i=\dot h_i-\dot\theta_i(p_i\cdot\tang_i+\sigma)$.
	Balance cancels all terms constant in $\sigma$ in \eqref{had}. Since $\F$ agrees with $\TT$ on the
	balanced family at any scale, summation by parts gives
	\[
	A^2D\TT(\alpha)[V]
	=-\sum_i\dot\theta_i\big(W(p_{i+1})-W(p_i)\big)
	=\sum_i W(p_{i+1})V_i .
	\]
	Thus $D\TT=0$ precisely when all the vertex values agree. For general
	$V$ with zero sum, subtracting a common constant from the vertex
	values leaves the derivative unchanged. Integration up to the maximum
	point $c$ of $u$ will give a convenient choice.
	
	\subsection{Two integrals at fixed normal angle}
	For $\theta_i<\theta<\theta_{i+1}$, Proposition~\ref{chart} gives a
	curve $s\mapsto X(\theta,s)$ from $v=p_{i+1}$ to $c$. Along this
	curve $\dd \mathbf p=n\dd g$, $g\dd g=\dd s-\dd u$ and, by \eqref{airy},
	$\dd\mathbf D=(m-s)\dd X-\mathbf p\dd u$. We seek an integral in terms of
	$Y=X-\mathbf p=kn+k_\theta\tang$ whose endpoint values involve $W$.
	First, $\dd((s-m)X+\mathbf D)=X\dd s-\mathbf p\dd u$. Subtracting
	$\mathbf p\,g\dd g=\dd(g^2\mathbf p/3)$ gives a primitive $F_1$ of $Y\dd s$.
	To recover $W$, we pair $F_1$ with $2X$ and use
	$2\mathbf D\cdot\dd X=\dd W$. More precisely, set
	\begin{align*}
		F_1&=(s-m)X-g^2\mathbf p/3+\mathbf D,\\
		F_2&=2X\cdot F_1-(s-m)|X|^2-W+g^4/6 .
	\end{align*}
	In $\dd F_2$ the term $-\tfrac23g^2\mathbf p\cdot\dd X=\tfrac23g^2\dd u$
	combines with $\dd(g^4/6)$ to give $\tfrac23 g^2\dd s$. Thus
	\begin{align*}
		\dd F_1&=Y\dd s,\\
		\dd F_2&=(|X|^2-2X\cdot \mathbf p)\dd s-\tfrac23g^2\mathbf p\cdot\dd X+\tfrac23g^3\dd g
		=(|Y|^2-g^2/3)\dd s .
	\end{align*}
	Integrate first on compact subintervals and pass to the endpoints,
	where $g=0$. Since $\mathbf D(v)=0$, the first identity gives
	$\int_0^\tau Y\dd s=mv+(\tau-m)c+\mathbf D(c)$. We have $m<\tau$
	because $u$ is nonconstant. Taking $c+\mathbf D(c)/(\tau-m)$ as
	origin makes $(\tau-m)c+\mathbf D(c)=0$.
	
	In these coordinates $F_2(0)=-m|v|^2-W(v)$, whereas
	\[
	F_2(\tau)=(\tau-m)|c|^2+2c\cdot\mathbf D(c)-W(c)
	=-W(c)-\frac{|\mathbf D(c)|^2}{\tau-m}.
	\]
	The upper endpoint is common to all gaps. We therefore put
	\begin{equation}\label{Edef}
		E_i=W(c)+\frac{|\mathbf D(c)|^2}{\tau-m}-W(p_{i+1}).
	\end{equation}
	Since $\sum_i V_i=0$, the angular derivative becomes
	\begin{equation}\label{angularF}
		D\TT(\alpha)[V]
		=\frac1{A^2}\sum_i W(p_{i+1}) V_i
		=-\frac1{A^2}\sum_i E_i V_i .
	\end{equation}
	Using \eqref{ks} and $v\cdot n=h$, we project the first integral onto
	$n$ and evaluate the second to obtain
	\begin{align}
		\int_0^\tau k\dd s=mh,\label{meanK}\\
		\int_0^\tau(k^2+k_\theta^2-g^2/3)\dd s-m|v|^2=-E_i.
		\label{strictE}
	\end{align}
	The first identity extends to side normals by bounded convergence.
	We retain this origin for the rest of the comparison.
	
	\subsection{The second Fourier harmonic}
	Write $Z=g^3/3$ and use subscripts $\theta$ and $s$ for angular
	and height derivatives, respectively. In an open gap, with
	$S=u_{nt}^2+u_{tt}^2$, inversion of the coordinate gradients gives
	\[
	X_\theta\cdot\tang=-gu_{tt}/S,\quad g_s=-\det(D^2u)/(gS),\quad
	k_{\theta\theta}+k=X_\theta\cdot\tang-g=-Z_s.
	\]
	Indeed $\grad g=(-u_{nn},-u_{nt})$ and $-u_{tt}-S=\det D^2u$. The Jacobian and
	orthogonality yield
	\[
	\int_P|\grad g|^2=\iint\left(g_\theta^2/g^2+g^2g_s^2\right)\dd\theta\dd s<\infty
	\]
	by Lemma~\ref{corner}. Since $Z_s=g^2g_s$ and $g$ is bounded, $Z_s$ and $k_{\theta\theta}$ are square integrable in the gaps and $Z$
	has zero vertical endpoint traces there. Both $k$ and $k_\theta$ are bounded. At a
	side normal take the common value $g=\sqrt{2s}$ on the slit. The identity
	$k_s=-1/g$ extends piecewise on this line, with continuity at the tip. In
	particular $\int_0^\tau 1/g\dd s=k(\theta,0)-k(\theta,\tau)$ is uniformly
	bounded, since $X$ and $g$ are bounded.
	
	The expression $k_{\theta\theta}+k$ is a vertical derivative, so integrating it once
	in height gives an equation with source $Z$; to recover $E_i$ we
	also need a quadratic expression, suggested by \eqref{strictE}.
	Define $\mathcal L(\theta,s)=\int_s^\tau k(\theta,r)\dd r$ and
	$I=mh^2-\int_0^\tau k^2\dd s$. Then, in the gaps and at the nodes respectively,
	\begin{align}
		\mathcal L_{\theta\theta}+\mathcal L&=Z,\quad
		[\mathcal L_\theta]_i=\Lambda_i(s):=\int_s^\tau L_i(r)\dd r,\label{eqL}\\
		I_{\theta\theta}+4I&=2E_i,\qquad [I_\theta]_i=\tfrac23\int_{e_i}g^3\dd\sigma.\label{eqI}
	\end{align}
	For the first equation integrate $-Z_s$ upwards. For the second use $h_{\theta\theta}=-h$,
	$h^2+(h_\theta)^2=|v|^2$ and
	$\int k Z_s=-\int k_s Z=\int g^2/3$, with vertical integrals from zero to
	$\tau$. Differentiating $I$ twice gives
	$ I_{\theta\theta}+4I=2m|v|^2-2\int(k^2+(k_\theta)^2-g^2/3)$, so \eqref{strictE} applies. For the
	integration by parts, first use heights $(\eps,\tau-\eps)$. The endpoint values
	of $kZ$ tend to zero since $k$ stays bounded and the two ends on an open gap are
	a vertex and $c$, where $g=0$. Moreover $k_s Z=-g^2/3$ is bounded. The $L^2$
	bounds for $k_{\theta\theta}$ and $Z_s$ justify passage to the limit against smooth angular
	tests supported inside the gap. This proves the identities in the weak sense.
	Angular traces follow by bounded convergence from \eqref{slit}. In fact
	$[h_\theta]_i=\ell_i=|e_i|$, and integrating the indicators defining $L_i(s)$ gives
	$\int L_i(s)\dd s=m\ell_i$. Hence
	\[
	[I_\theta]_i=2mh_i\ell_i-2\int_0^\tau(h_i-\sqrt{2s})L_i(s)\dd s
	=2\int_{e_i}\int_0^{g^2/2}\sqrt{2s}\dd s\dd\sigma.
	\]
	
	\subsection{An angle restriction at stationary polygons}
	By \eqref{Edef}, the forcing $2E_i$ in \eqref{eqI} is constant
	across all gaps at a stationary polygon. Testing against the
	second harmonic then gives a restriction on the largest gap.
	Write $q_i=1+\cos\alpha_i$.
	
	\begin{lemma}\label{angles}
		Let $P$ be a convex $N$-gon with torsion function $u$ and exterior
		angles $\alpha_i$. Set $m=T(P)/|P|$, $g=-\partial_\nu u$ on the open
		sides and $v=g/\sqrt{2m}$. For a function $F$ on $e_i$, write
		$\langle F\rangle_{e_i}=\ell_i^{-1}\int_{e_i}F\dd\sigma$.
		If $P$ is balanced, so that $\langle g^2\rangle_{e_i}=2m$
		for every $i$, then on each side
		\[
		\langle v\rangle_{e_i}>\frac{\sqrt3}{2},\qquad
		1<\langle v^3\rangle_{e_i}<\frac{3\sqrt3}{4}.
		\]
		If, in addition, $P$ is stationary for torsional rigidity at fixed
		area, then $q_i=1+\cos\alpha_i>2/5$ for every $i$.
	\end{lemma}
	\begin{proof}
		By Lemma~\ref{strict}, $v$ is nonnegative and concave on each side,
		and balance gives $\langle v^2\rangle_{e_i}=1$. In dimension one
		Berwald's inequality \cite[Satz~7]{Berwald} says that
		$((p+1)\langle v^p\rangle_{e_i})^{1/p}$ is nonincreasing for $p>0$.
		For distinct powers and zero endpoint values, equality requires
		a tent function \cite[Corollary~1.4]{LP} (see also \cite{GZ}). Analyticity on the open side excludes
		this case. Taking $p=1,2,3$ gives
		$2\langle v\rangle_{e_i}>\sqrt3>(4\varkappa_i)^{1/3}$, where
		$\varkappa_i=\langle v^3\rangle_{e_i}>1$ by the strict form of Jensen's inequality applied to $v^2$ with $t\mapsto t^{3/2}$.
		Put $K=3\sqrt3/4$.
		
		At stationarity the $E_i$ are equal by \eqref{angularF}. On the circle,
		the distribution $I_{\theta\theta}+4I$ is therefore a constant plus the point masses
		$[I_\theta]_i$ at the nodes. The test function $e^{2\ii\theta}$ has zero mean
		and lies in the kernel of $\partial_{\theta\theta}+4$. Hence the
		second Fourier coefficient of the sum of the point masses vanishes. Using \eqref{eqI} and
		the closure relation $\sum_i\ell_i\tang_i=0$ gives, respectively,
		\begin{equation}\label{cubic}
			\sum_i e^{2\ii\theta_i}\int_{e_i}g^3\dd\sigma=0,\qquad
			\sum_i\ell_i e^{\ii\theta_i}=0 .
		\end{equation}
		
		Let $v_0$ be the unit vector bisecting a gap of width $\alpha$ and
		$c_0=\cos(\alpha/2)$. Then $\zeta_i=n_i\cdot v_0\in[-1,c_0]$. By \eqref{cubic},
		$\sum\ell_i \zeta_i=\sum\ell_i \varkappa_i(2\zeta_i^2-1)=0$. If
		$c_0\leq1/\sqrt2$, the strictly convex function $\max(2t^2-1,K(2t^2-1))$
		dominates $\varkappa_i(2\zeta_i^2-1)$ at every $\zeta_i$. Its chord on this
		interval gives a strict bound at some index. Indeed there is a negative
		$\zeta_i$, and either it is interior or $\zeta_i=-1$ and $\varkappa_i<K$. The
		chord value at zero is therefore positive, giving $(Kc_0+2c_0^2-1)/(1+c_0)>0$.
		For larger $c_0$ this holds directly. The numerator is increasing for $c_0>0$
		and negative at
		$1/\sqrt5$. Thus $1+\cos\alpha=2c_0^2>2/5$.
	\end{proof}
	
	\subsection{An ascent direction}
	On the unit-area balanced family, regard $\TT(\alpha)$ as a function of
	the normal angles $\theta_i$ through $\alpha_i=\theta_{i+1}-\theta_i$.
	By \eqref{angularF}, its derivative with respect to $\theta_i$ is the
	negative of the centered first moment on $e_i$. Taking these derivatives
	as angular velocities gives gradient ascent in the variables $\theta_i$.
	The induced flow of the exterior angles is defined on all of
	$\mathcal D$ (Section~\ref{application}). Along this flow the rate of
	increase of $\TT$ is the sum of the squares of the centered first
	moments. This identity alone leaves open the question of rigidity.
	Can all these moments vanish while the gaps are unequal?
	
	To rule this out, we seek a variation of the gaps depending only
	on the angles, with strictly positive first derivative whenever
	the gaps are unequal. By Lemma~\ref{angles} it suffices to do this
	in the range $q_i\ge 2/5$. Within this range we assume only balance.
	We choose a threshold angle so that widening the smaller gaps and
	narrowing the larger ones preserves the sum of all gaps. Let $\rho$
	be the cosine of this threshold. Section~\ref{elimination} explains
	the choice of speeds.
	
	\begin{proposition}\label{geogain}
		Let $P$ be a balanced convex $N$-gon with exterior angle vector
		$\alpha\in\mathcal D=\{\beta\in(0,\pi)^N:\sum_i\beta_i=2\pi\}$.
		For $\beta\in\mathcal D$, let $\TT(\beta)$ denote the torsional rigidity
		of the unit-area balanced polygon with exterior angles $\beta$ given
		by Theorem~\ref{fixednormal}.
		Suppose that the $\alpha_i$ are not all equal and that
		$\cos\alpha_i\ge-3/5$ for every $i$. For a parameter $\rho\in\R$
		define the test velocities by
		\begin{equation}\label{directangle}
			V_i^{\mathrm{test}}=\frac12\min\left\{\sin\alpha_i,
			\frac{\cos\alpha_i-\rho}{\sin\alpha_i}\right\}.
		\end{equation}
		There is a unique $\rho$ for which $\sum_i V_i^{\mathrm{test}}=0$.
		For this choice,
		\begin{equation}\label{geodirect}
			D\TT(\alpha)[V^{\mathrm{test}}]>0.
		\end{equation}
	\end{proposition}
	
	We first deduce rigidity. Sections~\ref{elimination}--\ref{xenergy}
	prove Proposition~\ref{geogain}.
	
	\begin{proof}[Proof of Theorem~\ref{generalrigid}]
		At stationarity, \eqref{mom} gives balance and equal vertex values
		of $W$. Hence $D\TT=0$ by \eqref{angularF}. Lemma~\ref{angles}
		gives $q_i>2/5$, so unequal gaps contradict
		Proposition~\ref{geogain}. With equally spaced normals, the regular
		polygon is balanced by symmetry and is the unique normalized balanced
		representative by Theorem~\ref{fixednormal}. The converse follows
		from Proposition~\ref{variation}.
	\end{proof}
	
	\section{The angular variation on a common rectangle}\label{elimination}
	By \eqref{angularF} we must show that $\sum_i V_i^{\mathrm{test}}E_i<0$.
	Throughout Sections~\ref{elimination}--\ref{xenergy} we assume the
	hypotheses of Proposition~\ref{geogain}. We normalize $\tau=\max u=1$
	by scaling and keep the origin used in \eqref{meanK}. We will
	parametrize each angular gap by $0<t<1$ so that all comparisons
	take place on the same square $0<t,s<1$. Write
	\[
	c_i=\cos\alpha_i,\quad q_i=1+c_i,\quad d_i=1-c_i,\quad
	\lambda_i=\sin\alpha_i,\quad \vpi_i=\tan(\alpha_i/2),
	\]
	\[
	P_0=\sum_i\vpi_i,\quad \av{b}=\sum_i\frac{\vpi_i}{P_0}b_i .
	\]
	In particular $\lambda_i=\vpi_iq_i$ and $\lambda_i^2=d_iq_i$.
	Thus $\av{\cdot}$ denotes a weighted average over the gaps.
	The weights come from integrating the sine interpolant of
	Section~\ref{supportvar}. The sum $P_0$ is also the area of the
	polygon with these normals circumscribed about the unit disk,
	since the two right triangles formed by the center, the vertex
	of exterior angle $\alpha_i$ and the two adjacent points of
	tangency have combined area $\vpi_i$. Below, $j=i+1$ on gap $i$.
	
	\subsection{The endpoint data}
	The two quadratic terms in \eqref{strictE} suggest pairing
	$k(\theta,\cdot)$ with $h(\theta)$. On $L^2(0,1)\times\R$ use the
	following vector and bilinear form, and for $z\in H^1_0(0,1)$
	define $\mathfrak d z$ by
	\[
	\mathbf X=(k,h),\qquad [(k,h),(l,H)]=\int_0^1 kl\dd s-mhH,\qquad
	\mathfrak{d}z=(z_s,0).
	\]
	In these sections $f=1/g$ and $f_0=(2s)^{-1/2}$.
	Thus $f\ge f_0$ since $g^2/2\le s$, with equality on the slits. Also
	$[\mathfrak{d}z,\mathbf X]=\int_0^1 zf\dd s$ for $z\in H^1_0(0,1)$.
	By Section~\ref{dagraph}, on each open gap,
	\[
	\mathbf X_{\theta\theta}+\mathbf X=-\mathfrak{d}Z,\quad [\mathbf X,\mathbf X]=-I,\quad
	[\mathbf X_\theta,\mathbf X_\theta]+[\mathbf X,\mathbf X]-\int_0^1 g^2/3\dd s=-E_i .
	\]
	At node $\theta_i$ put $k_i(s)=k(\theta_i,s)$,
	$\mathbf X_i=\mathbf X(\theta_i)=(k_i,h_i)$ and $f_i^e(s)=f(\theta_i,s)$. All slits extend above $m$ by balance and nonconstancy of the
	flux. Thus $k_i=h_i-\sqrt{2s}$ below $m$. For $\delta\mathbf X=\sum_i \gamma_i \mathbf X_i$ with $\sum_i \gamma_i=0$, write
	$\delta k=\sum_i \gamma_i k_i$. Then
	\begin{equation}\label{nodalnorm}
		|\delta\mathbf X|^2=[\delta\mathbf X,\delta\mathbf X]=\int_m^1(\delta k)^2\dd s,
		\qquad \int_m^1\delta k\dd s=0 ,
	\end{equation}
	the second identity following from \eqref{meanK}. Continuity at $m$
	gives positive definiteness on the space of these differences. Moreover the jump $N_i=[\mathbf X_\theta]_i$ satisfies
	\begin{equation}\label{jump}
		N_i=(L_i(s),\ell_i),\qquad [N_i,\mathbf X]=-\int_0^1\Lambda_i f\dd s.
	\end{equation}
	Indeed $\Lambda_i(0)=m\ell_i$ and $\partial_s\Lambda_i(s)=-L_i(s)$.
	Integrate by parts using $k(0)=h$.
	
	\subsection{Parametrization of a gap by a chord}
	For $0\le t\le1$ let $r$ and $\theta$ be the polar coordinates
	of the point at fraction $t$ along the chord from $n_i$ to $n_j$.
	Evaluate $f$ at $(\theta(t),s)$ and write
	\[
	r n(\theta)=(1-t)n_i+tn_j,\quad r^2=1-2d_i t(1-t),\quad
	\Phi_i=rf,\quad z_i=\frac{q_i}{3\Phi_i^3},\quad
	\aff_i=(1-t)f_i^e+tf_j^e.
	\]
	Then $\theta_t=\lambda_i/r^2$ and $r_{tt}=\lambda_i^2/r^3$.
	For $F=r\mathbf X$, the terms in $\mathbf X_\theta$ cancel, giving
	$F_{tt}=-d_i\mathfrak{d}z_i$. Let $G_t$ be the Green operator for $-\partial_{tt}$ on $(0,1)$
	with homogeneous Dirichlet boundary conditions. Its kernel is $\min(t,t')-tt'$.
	Solving and then differentiating the first component in height gives
	\begin{equation}\label{rect}
		F=(1-t)\mathbf X_i+t\mathbf X_j+d_i\mathfrak{d}G_t z_i,\qquad
		\aff_i=\Phi_i-d_iGz_i,\qquad G:=-\partial_{ss}G_t .
	\end{equation}
	Use $(a,b)=\iint ab\dd t\dd s$ on the unit square, regarding
	functions of $s$ alone as constant in $t$. On
	$L^2_tH^1_{0,s}:=L^2((0,1)_t;H^1_0((0,1)_s))$ set
	$(a,b)_G=(a_s,G_t b_s)$ and $\|a\|_G^2=(a,a)_G$.
	This is nonnegative by integration by parts in $t$.
	The $z_i$ belong to this space by
	Section~\ref{dagraph} and $r\ge\cos(\alpha_i/2)>0$. Both $\Phi_i$ and
	$\aff_i$ have uniformly bounded vertical $L^1$ norms by \eqref{ks}.
	Hence the last identity in \eqref{rect} may be tested against any
	$a\in L^2_tH^1_{0,s}$, using $\|a(t,\cdot)\|_\infty\le\|a_s(t,\cdot)\|_2$
	and $(a,Gz_i)=(a,z_i)_G$ in the weak sense.
	
	Put $I_i=I(\theta_i)$. The endpoint formula we need is
	\begin{equation}\label{gap}
		q_i E_i= I_i+I_j-\frac{c_i}{d_i}|\mathbf X_i-\mathbf X_j|^2+c_i(z_i,\aff_i).
	\end{equation}
	Indeed $[F,F]=-r^2 I$ is quadratic in $t$ by \eqref{eqI}, since $rn$
	is affine. Suppress $i$ on the coefficients. Its constant half second
	derivative is
	\[
	J_0=[F_t,F_t]-d\int_0^1 z_i\Phi_i\dd s
	= |\mathbf X_i-\mathbf X_j|^2-d(z_i,\aff_i).
	\]
	For the second equality integrate in $t$. Subtracting the chord in
	\eqref{rect} removes the cross term in the derivative norm, and
	integration by parts gives $d(z_i,\Phi_i-\aff_i)$ for the remainder.
	At $t=0$ we have $2[F_t(0),\mathbf X_i]=I_i-I_j-J_0$ and
	$\mathbf X_\theta(\theta_i+)=F_t(0)/\lambda+\vpi \mathbf X_i$.
	The one-sided limits follow from \eqref{rect} and bounded convergence
	for $g^2/r^2$. Substitution in the formula for $-E_i$ yields
	$-E_i=cJ_0/\lambda^2-(I_i+I_j)/q$, proving \eqref{gap}.
	
	\subsection{Summing the jumps}\label{sumjumps}
	Put $\mathbf X_*=\av{(\mathbf X_i+\mathbf X_j)/2}$, $\Psi_i=\mathbf X_i-\mathbf X_*$, $f_*=\av{(f_i^e+f_j^e)/2}$
	and $\bar z(s)=\av{\int_0^1 z_i(t,s)\dd t}$. Let $\Psi=\omega_i n$ be the
	sine interpolant of $\Psi_i$ on each gap, with $\omega_i$ a linear map
	from $\R^2$ into the space of nodal differences.
	Put $K=-L$, with $L$ as in Section~\ref{supportvar}.
	We write $(K\Psi)_i=\sum_j K_{ij}\Psi_j$ and $(K\mathbf X)_i=\sum_j K_{ij}\mathbf X_j$
	for its action on nodal values and $K(\Psi)$ for its quadratic form.
	We use the Hilbert--Schmidt norm $|\omega_i|$, whose square is the sum of the squared norms of the columns. By interpolation,
	\[
	\int_\T \Psi=0,\quad
	q_i|\omega_i|^2=|\Psi_i|^2+|\Psi_j|^2+\frac{c_i}{d_i}|\Psi_i-\Psi_j|^2,\quad
	K(\Psi)=\int_\T(|\Psi_\theta|^2-|\Psi|^2)=\sum_i[(K\Psi)_i,\Psi_i].
	\]
	The columns of $\omega_i$ in the bisector frame are
	$(\Psi_i+\Psi_j)/(2\cos(\alpha_i/2))$ and $(\Psi_j-\Psi_i)/(2\sin(\alpha_i/2))$.
	
	Write
	\[
	L_\partial=\sum_i\ell_i,\qquad h_*=\av{(h_i+h_j)/2}=\frac{L_\partial}{2P_0},
	\]
	\[
	R(s)=\frac{\sum_iL_i(s)}{L_\partial},\quad
	\Lambda_*=\frac{\sum_i\Lambda_i}{P_0}=2h_*\int_s^1R(r)\dd r ,
	\]
	\[
	\jm=h_*^2\int_0^1 R(1-R)\dd s,\qquad
	R_i^0=(\Lambda_*,\aff_i-f_0)\ge0,\qquad S_{\mathrm{c}}=\av{R_i^0}.
	\]
	The formula for $h_*$ follows from the row sums of $L$. The function
	$R$ is the survival function of $g^2/2$ under normalized arclength, so
	$\int R=m$ and $\jm>0$. Taking the two endpoint derivatives of \eqref{rect}
	gives
	\[
	N_i=-(K\mathbf X)_i+\mathfrak{d}\!\int_0^1
	\{\vpi_i(1-t)z_i+\vpi_{i-1}t z_{i-1}\}\dd t .
	\]
	Summing, and separately pairing with $\Psi_i$ and summing, gives
	\begin{equation}\label{cov}
		\frac1{P_0}\sum_iN_i=2\mathbf X_*+\mathfrak{d}\bar z,\qquad
		\frac{K(\Psi)}{P_0}+S_{\mathrm{c}}=\av{(z_i,\aff_i-f_*)}.
	\end{equation}
	Indeed, the contribution of $\mathbf X_*$ to $\sum_i[(K\mathbf X)_i,\Psi_i]$ vanishes
	by the row sums of $K$ and $\av{\Psi_i+\Psi_j}=0$. Also,
	\eqref{jump} gives $\sum_i[N_i,\Psi_i]/P_0=S_{\mathrm{c}}$ since $f_i^e=f_0$
	on the support of $\Lambda_i$ up to null sets.
	
	The left-hand side of the first identity in \eqref{cov} is
	$(2h_*R,2h_*)$, whose pairing with itself is $-4\jm$.
	Thus $-[\mathbf X_*,\mathbf X_*]=\jm+(\bar z,f_*)+\|\bar z_s\|_2^2/4$. Pairing that
	identity with $\Psi_i+\Psi_j$ gives
	$-[\mathbf X_*,\Psi_i+\Psi_j]=(\Lambda_*+\bar z,\aff_i-f_*)$.
	Expanding $I_i+I_j$ about $\mathbf X_*$ in \eqref{gap} now gives
	\begin{equation}\label{gap2}
		q_i E_i=2(\jm-S_{\mathrm{c}})+\tfrac12\|\bar z_s\|_2^2
		+2R_i^0+2(\bar z,\aff_i)-q_i|\omega_i|^2+c_i(z_i,\aff_i).
	\end{equation}
	
	\subsection{Choosing the rates of change of the exterior angles}\label{scalarsec}
	Write $V_i=\lambda_i\xi_i$, $x_i=q_i\xi_i$ and $\Gamma=-2\av{\xi_i}$.
	The constraint $\sum_i V_i=0$ is equivalent to $\av{x_i}=0$. Put $A_i=1+c_i\xi_i$ and $C_i=1-2\xi_i$.
	Let $Y\in L^2_tH^1_{0,s}$ be symmetric about $t=1/2$ and satisfy
	$\int_0^1 Y(t,s)\dd t=\bar z(s)$. Since $\aff_i$ is affine in $t$,
	$(Y,\aff_i)=(\bar z,\aff_i)$. Multiplying \eqref{gap2} by $-\xi_i$,
	averaging and using \eqref{cov} yields
	\begin{align}
		\frac{A^2}{P_0}D\TT[V]
		&= \Gamma(\jm-S_{\mathrm{c}})+\av{C_iR_i^0}
		+\frac{K(\Psi)}{P_0}+\av{x_i|\omega_i|^2}+\mathcal R,\label{widentity}\\
		\mathcal R
		&=\frac{\Gamma}{4}\|\bar z_s\|_2^2-\av{(A_i z_i-C_iY,\aff_i)} .\nonumber
	\end{align}
	We explain how \eqref{widentity} leads to Proposition~\ref{geogain}.
	In the remainder of this section we choose the velocities so that
	$\Gamma>0$ and $C_iR_i^0\ge0$, and use the freedom in $Y$ to prove
	$\mathcal R\ge0$ in Lemma~\ref{rectgood}. The difficulty is that
	the weights $x_i$ change sign. Although $K(\Psi)\ge0$ since $\Psi$ has
	mean zero, it vanishes on the first harmonic, which the weighted
	term couples to the higher harmonics.
	
	The first harmonic of $\Psi$ is $a n(\theta)$, where
	$a=\pi^{-1}\int_\T \Psi n^{\mathsf T}\dd\theta$.
	We use the Hilbert--Schmidt norm for $a$ as for $\omega_i$.
	Put $\Rr=P_0/\pi$ and $D=\Rr-1>0$, since
	$\tan(\alpha_i/2)>\alpha_i/2$. In Section~\ref{signsec} we bound
	the combined contribution of $K(\Psi)/P_0$ and
	$\av{x_i|\omega_i|^2}$ from below in terms of $|a|^2$.
	Together with the sign estimates from this section, Lemma~\ref{angularuniform}
	will give
	\[
	\frac{A^2}{P_0}D\TT[V^{\mathrm{test}}]
	\ge \Gamma\left(\jm-S_{\mathrm{c}}-\frac{|a|^2}{4\Rr D}\right).
	\]
	Section~\ref{xenergy} then uses the boundary flux to show that the
	quantity in parentheses is strictly positive.
	
	To ensure $C_iR_i^0\ge0$ we impose $\xi_i\le1/2$.
	On using \eqref{rect} and completing the squares in $z_i-Y$, the
	coefficient of $(Y,z_i)_G$ is $D_i=d_i(2A_i-C_i)=d_i(1+2x_i)$.
	To make these coefficients equal before imposing the upper bound,
	introduce a common value $d_*$ and set $q_*=2-d_*$.
	Solving $D_i=d_*$ for $\xi_i$ and capping the result at $1/2$ gives
	\begin{equation}\label{wcut}
		\xi_i=\min\left\{\frac12,\frac{q_i-q_*}{2q_i d_i}\right\},\qquad
		d_*=2-q_* .
	\end{equation}
	The mean of $x_i$ changes sign between the smallest and largest $q_i$,
	decreasing strictly there by the term with smallest $q_i$. Outside
	that interval it has a strict sign. Thus there is a unique $q_*$ for which $\sum_i V_i=0$, and $V=V^{\mathrm{test}}$ with $\rho=q_*-1$. In particular
	\[
	\Gamma=\frac2{q_*}\av{(q_i-q_*)\xi_i}>0,\qquad
	-1/(2q_i)<\xi_i\le1/2,\qquad A_i>0,\quad 0<D_i\le d_* .
	\]
	By \eqref{wcut}, $\xi_i=1/2$ if and only if $q_*\le q_i(q_i-1)$.
	For $\xi_i<1/2$ we have $D_i=d_*$.
	
	\begin{lemma}\label{rectgood}
		Let $P$ be a balanced convex $N$-gon whose exterior angles $\alpha_i$
		are not all equal. Suppose that
		$q_i=1+\cos\alpha_i\ge2/5$ for every $i$, and scale $P$ so that its
		torsion function $u$ satisfies $\max_P u=1$. Set $d_i=1-\cos\alpha_i$
		and choose $\xi_i$ by \eqref{wcut}, with $q_*$ determined by
		$\sum_i\sin\alpha_i\,\xi_i=0$. Then the remainder $\mathcal R$ in the
		angular variation formula \eqref{widentity} is nonnegative.
	\end{lemma}
	\begin{proof}
		For $z>0$ and $Y\ge0$, the arithmetic--geometric mean inequality
		applied to $z^{2/3},Yz^{-1/3},Yz^{-1/3}$ gives
		$z^{2/3}+2Yz^{-1/3}\ge3Y^{2/3}$. Since $\Phi_i=(q_i/(3z_i))^{1/3}$,
		this suggests the weights
		\[
		v_i=(q_i/q_*)^{1/3},\quad
		b_i=\frac{v_i(2A_i+C_i)}3,\quad \eta=\av{b_i^3}^{1/3},\quad
		w_i=b_i^3/\eta^3 .
		\]
		We claim $b_i\ge1$ and
		\begin{equation}\label{weightpoly}
			b_i^3-3v_i C_i+2\le 2(1+1/q_*)x_i .
		\end{equation}
		Omit the index $i$. If $\xi=1/2$, $C=0$ and $b=v(1-d/3)$, with
		$v^3(1-d)\ge1$. Thus $b\ge1$ and the right side minus the left
		is $d\{v^3(1-d/3+d^2/27)-1\}>0$. If $\xi<1/2$, substitution gives
		\[
		b=\frac{2v+v^{-2}}3,\qquad
		2\{(1+1/q_*)x-v(A-C)\}
		=\frac32(b-1)+\frac{d_*(v-1)^2(v+2)}{2d}.
		\]
		Since $1/\sqrt3<v<\sqrt3$, convexity and the minimum at one give
		$1\le b<7/5$. The displayed expression dominates
		$(b-1)^2(b+2)$, proving \eqref{weightpoly}. Averaging and using
		$\eta^3+2\ge3\eta$ yields $\av{v_i C_i}\ge\eta\ge1$.
		
		Let $\mathbb E_w$ use the weights $\vpi_i w_i/P_0$ and set
		$\Theta=\mathbb E_w D_i+2\Gamma$. We need
		\begin{equation}\label{weightbound}
			\Theta\ge d_*,\qquad H_0:=\av{(w_i-1)D_i-d_i^2\xi_i}\ge0 .
		\end{equation}
		If $\xi_i=1/2$, then $w_i\le q_i/q_*$ and $0\le d_*-D_i\le q_i-q_*$.
		Hence $d_*-\mathbb E_wD_i\le
		2\sum_{i:\,\xi_i=1/2}(\vpi_i/P_0)(q_i-q_*)/q_*\le 2 \Gamma$.
		For the second inequality write
		\[
		H_0=\av{x_i({d_*}^2/q_*-d_i^2/q_i)-(w_i-1)(d_*-D_i)} .
		\]
		The first summand is nonnegative by monotonicity of $(2-q)^2/q$.
		When $\xi_i=1/2$, it equals $(q_i-q_*)(4-q_iq_*)/(2q_*)$, which is at least
		$(q_i-q_*)^2/q_*$ and so covers the second term.
		
		It remains to choose $Y$ so that averaging controls the powers and
		integration by parts controls the mixed terms. Put
		$\beta_i=D_i/\Theta$, $\nu=\Theta/(2\Gamma)>1$. By \eqref{weightbound},
		$0<\beta_i\le1$ and $\mathbb E_w\beta_i=1-1/\nu$.
		In the variable $x=|2t-1|$, set
		\[
		a_i(x,s)=\frac{z_i((1+x)/2,s)+z_i((1-x)/2,s)}{2w_i},\quad
		B(x,s)=\mathbb E_w(\beta_i a_i(x,s)).
		\]
		For $a,b\in L^2_tH^1_{0,s}$ symmetric about $t=1/2$, write
		$\widehat a(x,s)=a((1+x)/2,s)$ and similarly for $b$.
		Since $\partial_tG_t a_s$ and $\partial_tG_t b_s$ vanish at $t=1/2$,
		integration by parts gives
		\[
		(a,b)_G=\frac14\int_0^1\!\int_0^1
		\left(\int_0^x\widehat a_s(r,s)\dd r\right)
		\left(\int_0^x\widehat b_s(r,s)\dd r\right)\dd x\dd s .
		\]
		To integrate $\av{D_i(Y,z_i)_G}$ by parts, we seek $\widehat Y$
		such that $\int_0^x(B_s-\widehat Y_s)(r,s)\dd r=-x\widehat Y_s(x,s)/\nu$.
		This leads to
		\[
		Y(t,s)=\widehat Y(x,s)=\nu x^{\nu-1}
		\left\{\mathbb E_w\left((1-\beta_i)\int_0^1 a_i(r,s)\dd r\right)
		+\int_x^1 r^{-\nu} B(r,s)\dd r\right\}.
		\]
		The operator on the $a_i$ is positive, sends constants to themselves
		and, by Fubini, has integral $\mathbb E_w\int a_i=\bar z$.
		Thus Jensen's inequality gives a contraction in the corresponding $L^2$ norms.
		The operator commutes with weak differentiation in $s$ and preserves zero
		height traces by approximation, so $Y$ is admissible.
		Applying Jensen's inequality also to the average of the two reflected values in $a_i$ gives
		$\iint Y^{2/3}\ge\iint\av{w_i^{1/3}z_i^{2/3}}$. Consequently
		\[
		(3/q_*)^{1/3}\av{(A_i z_i-C_iY,\Phi_i)}
		\le\frac32\iint\av{b_i z_i^{2/3}-v_i C_iY^{2/3}}\le0.
		\]
		
		For $F(x,s)=\int_0^x\widehat Y_s(r,s)\dd r$ the formula above gives
		$\int_0^x B_s=F-xF_x/\nu$ by Fubini. Only the symmetric part of
		$z_i$ contributes against $Y$ since $G_t$ commutes with reflection.
		Using $F(1,s)=\bar z_s$ we therefore obtain
		\[
		\av{D_i(Y,z_i)_G}
		=\frac{\Theta}4\iint F(F-xF_x/\nu)\dd x\dd s
		=(\Theta+\Gamma)\|Y\|_G^2-\frac{\Gamma}4\|\bar z_s\|_2^2 .
		\]
		Finally $\Theta+\Gamma-\av{d_i A_i}=H_0$ since
		$d_i(A_i-C_i)=d_i(3-d_i)\xi_i$ and $\av{d_i\xi_i}=-\Gamma$.
		Substitution in \eqref{widentity} using \eqref{rect} gives
		$\mathcal R\ge\av{d_i A_i\|z_i-Y\|_G^2}+H_0\|Y\|_G^2\ge0$.
	\end{proof}
	
	\section{A lower bound in terms of the first Fourier harmonic}\label{signsec}
	The quadratic form $K(\Psi)$ vanishes on the first harmonic, and the
	weighted term in \eqref{widentity} couples it to the other modes.
	We bound the sum of these two terms from below in terms of the
	first harmonic $a n(\theta)$.

	\begin{lemma}\label{angularuniform}
		Let $\alpha_1,\ldots,\alpha_N\in(0,\pi)$ be the successive gaps between
		nodes on $\T=\R/(2\pi\mathbb Z)$, with $\sum_i\alpha_i=2\pi$.
		Suppose the gaps are not all equal and $q_i=1+\cos\alpha_i\ge2/5$
		for every $i$. Set $\vpi_i=\tan(\alpha_i/2)$, $P_0=\sum_i\vpi_i$ and
		$\av{b_i}=P_0^{-1}\sum_i\vpi_i b_i$. With $d_i=1-\cos\alpha_i$, choose $\xi_i$ by \eqref{wcut}
		so that $\sum_i\sin\alpha_i\,\xi_i=0$, and put
		\[
		x_i=q_i\xi_i,\qquad \Gamma=-2\av{\xi_i},\qquad
		\Rr=P_0/\pi,\qquad D=\Rr-1.
		\]
		Let $\Psi$ be any continuous mean-zero sine interpolant on $\T$ with
		values in a finite-dimensional real inner product space. Thus on gap
		$i$ we have $\Psi(\theta)=\omega_i n(\theta)$, where
		$n(\theta)=(\cos\theta,\sin\theta)$ and $\omega_i$ is linear. Set
		\[
		K(\Psi)=\int_\T (|\Psi_\theta|^2-|\Psi|^2)\dd\theta,\qquad
		a=\frac1\pi\int_\T \Psi n^{\mathsf T}\dd\theta.
		\]
		With the Hilbert--Schmidt norm on the maps $\omega_i$ and $a$, one has
		\[
		\frac{K(\Psi)}{P_0}+\av{x_i|\omega_i|^2}
		\ge -\frac{\Gamma}{4\Rr D}|a|^2 .
		\]
	\end{lemma}
	\begin{proof}
		Write $B_i=\omega_i-a$. On gap $i$, $v=\Psi-an=B_i n$. Since $v$
		has only frequencies $|j|\ge2$, Parseval's identity gives
		\[
		K(\Psi)=K(v)\ge\frac35\int_\T(|v_\theta|^2+|v|^2)\dd\theta
		=\frac35\sum_i\alpha_i|B_i|^2,\qquad \sum_i\alpha_i B_i=0 .
		\]
		For the last identity integrate $v n^{\mathsf T}+v_\theta(n_\theta)^{\mathsf T}$.
		Set
		\[
		t_i=1+2x_i=\min(3-d_i,d_*/d_i),\quad
		C=\frac{12}5,\quad W_i=C\frac{\alpha_i}{2\vpi_i},\quad
		\mathfrak J=\av{\frac{(t_i-1)^2}{W_i+t_i-1}}.
		\]
		Then $\av t=1$, $\av W=C/\Rr$, and $W_i>1$ since $\vpi_i\le2$
		and $\arctan 2>1.104$. The latter follows from
		$\arctan 2=\pi/2-\arctan(1/2)$ and the alternating series through
		degree five. Also $\mathfrak J>0$ since $t_i=1$ for all $i$ would give equal gaps.
		In the cross term with $a$ we may add $hW_i$ to $t_i-1$, for any $h$.
		Completing the square gives
		\begin{align*}
			\frac{K(\Psi)}{P_0}+\av{x_i|\omega_i|^2}
			&\ge-\frac{|a|^2}2\min_h\av{\frac{(t_i-1+hW_i)^2}{W_i+t_i-1}}\\
			&=-\frac{|a|^2}2\min_h\{(1-h)^2\mathfrak J+h^2 C/\Rr\}
			=-\frac{|a|^2}{2(1/\mathfrak J+\Rr/C)} .
		\end{align*}
		
		We now reduce the desired bound to an inequality for a probability
		measure supported on two points. Write $E=1-1/\Rr$ and
		$\chi_i=W_i/C=\alpha_i/(2\vpi_i)$.
		It remains to prove
		\begin{equation}\label{targetratio}
			\frac{\Gamma(1-E)}{2E}\left(\frac{\av\chi}{\mathfrak J}+\frac1C\right)\ge1,\qquad
			\Gamma=\av{\frac{1-t_i}{2-d_i}} .
		\end{equation}
		For $0<d\le8/5$ and $p=\sqrt{d/(2-d)}$ we use
		\begin{equation}\label{rational}
			\frac{1-\arctan(p)/p}{d}
			=\frac12\int_0^1\frac{y^2\dd y}{1-d(1-y^2)/2}
			\le\frac1{6-cd}\le\beta,\qquad c=\frac{85}{56},\quad\beta=\frac7{25}.
		\end{equation}
		Indeed the reciprocal of the integral expression is concave by
		Cauchy--Schwarz after two differentiations. Its values at $0,8/5$
		are $6$ and at least $25/7$ respectively, by the bound on $\arctan 2$.
		
		Put $l=d_*$, $y_i=l/t_i$ and $\chi(y)=1-\beta y$. Then $d_i\le y_i\le8/5$, with strict
		inequality on the left possible only for $t_i>1$.
		Define the comparison quantities
		\[
		\widetilde\Gamma=\av{\frac{1-t_i}{2-y_i}},\qquad
		\widetilde E=\av{\frac{y_i}{6-cy_i}},\qquad
		\widetilde\chi_i=\chi(y_i),
		\]
		\[
		\widetilde{\mathfrak J}=
		\av{\frac{(t_i-1)^2}{C\widetilde\chi_i+t_i-1}}.
		\]
		Since $d_i<y_i$ implies $t_i>1$, we have $\widetilde\Gamma\le\Gamma$.
		By \eqref{rational} and $E=\av{1-\chi_i}$, we have
		$E\le\widetilde E<1$ and $\widetilde\chi_i\le\chi_i$.
		As $C\widetilde\chi_i>1$, it follows that $\widetilde{\mathfrak J}\ge\mathfrak J$.
		It therefore suffices to prove \eqref{targetratio} for the modified quantities.
		We suppress the tildes for the rest of this proof.
		Regard $t=t_i$ as a random variable under
		$\av{\cdot}$. With $S=l/2$ we have
		\[
		\frac{5l}8\le t\le3,\qquad
		\Gamma=\frac{l}{4(1-S)}\av{\frac{(t-1)^2}{t-S}}>0 .
		\]
		Fixing $\Gamma$ is therefore equivalent to fixing $\av{1/(t-S)}$.
		
		Among probability measures on $[5l/8,3]$ with this moment and mean
		one, the measure supported on $\{r,3\}$ with
		$5l/8\le r<1$ maximizes $\av{1/(t-p)}$ simultaneously for all
		$p\le S$. Such an $r$ exists by varying $r$ from $1$ to $5l/8$
		and using convexity and the endpoint chord for $1/(t-S)$.
		For $p<S$ the majorant
		\[
		\frac1{t-p}+
		\frac{(S-p)(3-t)(t-r)^2}{(3-p)(r-p)^2(t-p)(t-S)}
		\]
		agrees with $1/(t-p)$ at $r,3$ and is a linear combination of
		$1,t,1/(t-S)$, since its pole at $p$ cancels. This proves the assertion.
		
		Consequently this measure maximizes $E$ and minimizes $\av\chi$
		(use $p=cl/6,0$). It also maximizes $\mathfrak J$. Indeed
		\[
		\frac1{C\chi(l/t)+t-1}=\frac{t}{t^2+(C-1)t-C\beta l}
		\]
		has positive residues at both poles, and the positive pole is below
		$S$ since $C(1-2\beta)>1$. Multiplying by $(t-1)^2$ preserves
		nonnegative residues and adds only an affine term. Thus it suffices
		to prove \eqref{targetratio} for this measure.
		
		Set $v=l/r\le8/5$. Substituting the masses $2/(3-r)$ at $r$ and
		$(1-r)/(3-r)$ at $3$ gives for the left side of \eqref{targetratio}
		\[
		\frac{v(1-E)}{2E(6-rv)(2-v)}
		\{\chi(rv/3)(C\chi(v)+r-1)+2\chi(v)\}.
		\]
		Here $E\le (2+r)v/(3(6-cv))$ and the braces are at least
		$C+1-(C+2)\beta v+r(1-C\beta v/3)$. With $c\le1.52$ it suffices to check
		\[
		(18-(6.56+r)v)\{3.4-1.232v+r(1-0.224v)\}
		-2(2+r)(6-rv)(2-v)>0 .
		\]
		All decimals denote exact rationals. As a quadratic in $r$ its leading
		coefficient is $v(3-1.776v)\le9/7$. At $r=0,1$ the polynomials are
		$13.2-20.48v+8.08192v^2$ and $7.2-11.472v+5.00736v^2$,
		respectively greater than $1/5$ and $3/5$ by completing the square.
		Interpolation gives the lower bound $(1+2r)/5-9r(1-r)/7>0$.
	\end{proof}
	
	\section{The first harmonic and the boundary flux}\label{xenergy}
	We prove
	\begin{equation}\label{upperpure}
		|a|^2<4\Rr D(\jm-S_{\mathrm{c}}).
	\end{equation}
	We use one energy identity to estimate both the variation of the first
	Fourier coefficient of $k$ with $s$ and the change in this coefficient
	caused by interpolation. To compare this energy with
	$\jm$, we will use the concavity of the flux on each side.
	
	\subsection{An energy identity for the mean-zero part of \texorpdfstring{$k$}{k}}
	Let $\AM v=(2\pi)^{-1}\int_\T v\dd\theta$ and
	$\Eu(v,w)=\AM(v_\theta w_\theta-vw)$, with $\Eu(v)=\Eu(v,v)$.
	In this section $\Delta_s=1-m$ denotes the length of the height interval
	$(m,1)$. Write $x=1-s$, $y=s-m$ and put
	\[
	\bar k=\AM k,\quad \overline{\mathcal L}=\AM\mathcal L,\quad b=(3\overline{\mathcal L})^{1/3},\quad
	\lambda=\frac1{2\pi}\sum_i\Lambda_i=\Rr h_*\int_s^1R(r)\dd r .
	\]
	A subscript $m$ denotes evaluation at $s=m$.
	In particular $b,\bar k$ are positive below the top since
	$k=c\cdot n+\int_s^1 f\dd r$. Including the jumps in \eqref{eqL} gives
	\begin{equation}\label{circmeans}
		\mathcal L_{\theta\theta}+\mathcal L=Z+\sum_i\Lambda_i\delta_{\theta_i},
		\qquad \overline{\mathcal L}=\AM Z+\lambda,\qquad
		\AM(n Z)+\frac1{2\pi}\sum_i n_i\Lambda_i=0 .
	\end{equation}
	The last equality is obtained by testing against $n$.
	
	For any unit vector $e'$ the weight $1-e'\cdot n$ is nonnegative
	with mean one. Under this weight the mean of $Z$ is at most $\overline{\mathcal L}$
	by \eqref{circmeans}. Thus the mean of $f=(3Z)^{-1/3}$ is at least
	$1/b$ by Jensen's inequality, as well as at least $f_0$. Taking the least of
	these weighted means gives
	\begin{equation}\label{massdrift}
		\phi=\max\{f_0,1/b\},\qquad e=\AM f-\phi\ge|\AM(n f)|,\qquad
		\bar k\ge b\ge\sqrt{2x}.
	\end{equation}
	For the last two bounds, use $(\bar k)_s=-\AM f$ and ${\overline{\mathcal L}}_s=-\bar k$.
	Then $({\bar k}^2-b^2)_s=-2\bar k(\AM f-1/b)\le0$, so $\bar k\ge b$ and
	$(b^2)_s\le-2$ since $\bar k,b$ vanish at the top.
	
	Let $K_c=\Eu(k-\bar k)$ and
	$\mathcal B=\Eu(\mathcal L-\overline{\mathcal L},k-\bar k)|_{s=m}$.
	Testing \eqref{circmeans} in the angular form against
	$(\mathcal L-\overline{\mathcal L})_{ss}=f-\AM f$ and integrating in $s$ gives
	\begin{equation}\label{budget}
		\int_m^1 (K_c+\mathcal P)\dd s=\mathcal B,\qquad
		\mathcal P=\AM\{(\overline{\mathcal L}-Z)(f-f_0)\}\ge0 .
	\end{equation}
	In fact we can replace $\AM f$ in the test by $f_0$ since the first
	argument has zero mean. The atoms drop out as $f_i^e=f_0$ where
	$\Lambda_i>0$. The sign follows by writing
	$\mathcal P=-\operatorname{Cov}_{\theta}(Z,f)+\lambda(\AM f-f_0)$,
	where $\operatorname{Cov}_{\theta}(Z,f)=\AM(Zf)-(\AM Z)(\AM f)$.
	Chebyshev's integral inequality for $Z=1/(3f^3)$ and $f$
	gives $\operatorname{Cov}_{\theta}(Z,f)\le0$.
	
	Differentiating $\AM(k^2-k_\theta^2)$ also gives
	\begin{equation}\label{circlelower}
		K_c={\bar k}^2-\AM g^2-2\int_s^1 f_0(r)(-\lambda_s(r))\dd r .
	\end{equation}
	Indeed the derivative is $(\AM g^2)_s+2f_0\lambda_s(s)$, by
	$k_{\theta\theta}+k=-Z_s$ in the gaps, $2fZ_s=(g^2)_s$ and the jumps \eqref{slit}.
	The top values of $k,k_\theta$ are $c\cdot n,c\cdot n_\theta$.
	Both calculations can be made first on compact height intervals
	avoiding the finitely many slit tips. The separate traces are smooth
	there by the side derivative in Lemma~\ref{strict} and the coordinate
	Jacobian, and $f$ has matching values. Boundary terms are continuous
	through each tip by bounded convergence applied to $k,k_\theta$ and
	their height integrals. At the top use $(g^2)_s=2g g_s\in L^2$
	from Section~\ref{dagraph} and the uniform bound on $\int_0^1 f\dd s$.
	
	The same choice of $\phi$ gives lower bounds for both terms in
	\eqref{budget}. Namely,
	\begin{equation}\label{both}
		K_c(s)\ge 2\int_s^1 \bar k e\dd r,\qquad
		\mathcal P\ge \overline{\mathcal L}(e-\lambda/b^4)_+ .
	\end{equation}
	To see this, apply the tangent line bound for the concave function $Z\mapsto(3Z)^{2/3}$ at $Z=1/(3{\gamma}^3)$, namely
	$g^2\le 1/(3{\gamma}^2)+2\gamma Z$ for $\gamma>0$. Taking $\gamma=\phi$ gives
	$\AM g^2\le C-2\lambda\phi$, where
	\[
	C=\frac{1}{3\phi^2}+2\overline{\mathcal L}\phi,\qquad
	C_s=-2\bar k\phi+2\big(\overline{\mathcal L}-1/(3\phi^3)\big)\phi_s
	\ge -2\bar k\phi+2\lambda \partial_s f_0 .
	\]
	The bracket is zero on the branch $1/b$. On the other branch
	it lies in $[0,\lambda]$ since $Z\le(2s)^{3/2}/3$ and $\partial_s f_0<0$.
	The two formulas for $C$ agree where the branches meet, and $C=b^2$
	near the top. Integrating and using $\phi\ge f_0$ gives
	\[
	\AM g^2+2\int_s^1 f_0(-\lambda_s)\dd r\le 2\int_s^1 \bar k\phi\dd r .
	\]
	Subtract from ${\bar k}^2=2\int_s^1 \bar k\AM f\dd r$ in \eqref{circlelower}.
	For $\mathcal P=\overline{\mathcal L}\AM f-\AM g^2/3-\lambda f_0$ use the same tangent
	at $\gamma=1/b$. This gives
	$\mathcal P-\overline{\mathcal L}(e-\lambda/b^4)\ge \overline{\mathcal L}(\phi-1/b)-\lambda(f_0-1/b)\ge0$
	since $\overline{\mathcal L}\ge\lambda$, proving \eqref{both}.
	
	\subsection{The boundary term at \texorpdfstring{$s=m$}{s=m}}
	Let $\Gt$ be the Green operator for $-\partial_{\theta\theta}-1$
	with homogeneous Dirichlet boundary conditions on each gap. It is positive definite since
	$\alpha_i<\pi$, with nonnegative kernel
	$\sin(\min(x,y))\sin(\alpha_i-\max(x,y))/\sin\alpha_i$
	in coordinates from the left endpoint. In the chord notation,
	$\Gt1=1/r-1$ and $\AM\Gt1=D$. Put
	\[
	Z_m^0=(2m)^{3/2}/3,\qquad \delta Z_m(\theta)=Z_m^0-Z(\theta,m),\qquad
	v=\mathcal L(\theta,m)-Z_m^0,\qquad G_0=\AM v .
	\]
	At every node \eqref{meanK} gives $\mathcal L(\theta_i,m)=Z_m^0$.
	Consequently $v=\Gt \delta Z_m$ and, since $0<\delta Z_m<Z_m^0$ inside the gaps,
	\begin{equation}\label{mdata}
		0<G_0<D Z_m^0,\quad \AM(\delta Z_m v)\ge G_0^2/D,\qquad
		2\Delta_s\le b_m^2\le 2m\Rr^{2/3}.
	\end{equation}
	The middle bound is Cauchy--Schwarz for $\Gt$ applied to $\delta Z_m$ and $1$.
	Since $\Rr\le2/\arctan 2<20/11$, this implies $m>2/5$.
	
	Use \eqref{nodalnorm} to regard $\Psi$ as a function of $\theta,s$ for
	$m<s<1$. Under this isometry the first harmonic has squared norm
	$|a|^2=4\int_m^1|\AM(n\Psi)|^2\dd s$. Decompose
	\[
	k=k_*+\Psi+h^\circ,\qquad k_*=\av{(k_i+k_j)/2}.
	\]
	The error $h^\circ$ vanishes at the nodes, so $\Eu(\Psi,h^\circ)=0$.
	Also $\int_m^1\Psi\dd s=0$ and $\int_m^1 h^\circ\dd s=v$. Thus
	\begin{equation}\label{decomp}
		K_c=\Eu(\Psi)+\Eu(h^\circ)+(\AM h^\circ)^2,\qquad
		\mathcal B=\AM\{(\delta Z_m+G_0)h^\circ(\theta,m)\}.
	\end{equation}
	For the second identity use $\Eu(v,\Psi)=0$ and $\AM \Psi=0$.
	Integration from the bottom using \eqref{ks} and \eqref{meanK} gives
	\[
	h^\circ(\theta,m)=h_*\Gt1-\int_0^m(f-f_0)\dd s,\qquad
	v=\int_0^m(m-s)(f-f_0)\dd s .
	\]
	Here the support function interpolates the $h_i$ by sines and the
	constant nodal values $1$ interpolate to $1/r$.
	
	We have $\int_0^m(f-f_0)\dd s\ge3v/(2m)$.
	Indeed $\sqrt s(f-f_0)$ is nondecreasing. The support function of
	$\{\sqrt u\ge t\}$ in a fixed direction is concave in $t$
	by the concavity of $\sqrt u$ (Lemma~\ref{strict}), with derivative $-2t/g$.
	Hence $s/g^2=1/2+(t/g)^2$ increases with $s$ by
	Proposition~\ref{chart}, with constant value on a slit.
	Apply Chebyshev's integral inequality to the oppositely monotone
	functions $\sqrt s(f-f_0)$ and $m-s$ with weight $s^{-1/2}$ on $(0,m)$.
	The weighted mean of $m-s$ is $2m/3$. It follows that
	\begin{equation}\label{budgetdrop}
		\mathcal B\le \Rr h_*G_0-\frac{3\Rr}{2m D}G_0^2 ,
	\end{equation}
	by \eqref{mdata} and $\AM(\delta Z_m\Gt1)=G_0$.
	
	\subsection{Interpolation error and variation of the first harmonic with height}
	Let $\Pi$ be the orthogonal projection onto the mean-zero subspace of $L^2(m,1)$ and put
	$z=m/\Delta_s$, $\mathcal B_*=\Rr h_*^2mD/6$. By \eqref{budgetdrop},
	$\mathcal B\le \mathcal B_*$. In the height representation,
	\[
	a/2=\Pi\AM(nk)-\AM(n\Pi h^\circ).
	\]
	For the interpolation error, $\Eu(\Psi)\ge0$ by the periodic
	Wirtinger inequality. In the decomposition of $K_c$ in \eqref{decomp},
	the height average $v/\Delta_s$ of $h^\circ$ contributes
	$(\AM(\delta Z_m v)+G_0^2)/\Delta_s\ge\Rr G_0^2/(D\Delta_s)$ after integration in $s$.
	By \eqref{budget} and \eqref{budgetdrop} we get
	\[
	\int_m^1\Eu(\Pi h^\circ)\dd s\le\mathcal B-\frac{\Rr G_0^2}{D\Delta_s}
	\le \frac{\mathcal B_*}{1+2z/3}
	\]
	by maximizing the quadratic in $G_0$. For any $H$ vanishing at the
	nodes, $|\AM(n H)|^2\le D\Eu(H)$ by Cauchy--Schwarz and the nonnegative
	kernel of $\Gt$, testing on unit directions.
	
	To estimate $\Pi\AM(nk)$, use $k=c\cdot n+\int_s^1 f\dd r$ and
	$\|\Pi\mathbf 1_{(m,s)}\|_{L^2(m,1)}=l=\sqrt{xy/\Delta_s}$.
	By \eqref{massdrift} and Minkowski's integral inequality,
	$\|\Pi\AM(nk)\|_2\le\int_m^1 l e\dd s$.
	Write $e=e_0+e_c$ with $e_c=\min\{e,\lambda/b^4\}$. By
	\eqref{both}, Fubini and \eqref{budget},
	\[
	\int_m^1(2\bar k y+\overline{\mathcal L})e_0\dd s+\int_m^1 2\bar k y e_c\dd s\le \mathcal B_* .
	\]
	Denote the second integral by $\delta^2 \mathcal B_*$, $0\le\delta\le1$.
	By \eqref{massdrift}, $l\le 3(2\bar k y+\overline{\mathcal L})/(8\Delta_s)$, which reduces to
	$\sqrt{y/\Delta_s}\le(1+2y/\Delta_s)/(2\sqrt2)$.
	Also $e_c\le\lambda_m/(4\Delta_s x)$ by convexity of $\lambda$ and $\lambda(1)=0$.
	Consequently
	\[
	\int_m^1 l e_c\dd s
	\le \delta\left(\mathcal B_*\int_m^1\frac{x e_c}{2\Delta_s\bar k}\dd s\right)^{1/2}
	\le \delta\sqrt{\frac{\mathcal B_*\lambda_m}{4\sqrt2 {\Delta_s}^{3/2}}}.
	\]
	Combining the estimates yields
	\begin{equation}\label{firstbound}
		\frac{|a|}2\le
		\sqrt{\frac{D \mathcal B_*}{1+2z/3}}+\frac{3\mathcal B_*}{8\Delta_s}(1-\delta^2)
		+\delta\sqrt{\frac{\mathcal B_*\lambda_m}{4\sqrt2 {\Delta_s}^{3/2}}}.
	\end{equation}
	
	\subsection{Bounds from the distribution of the flux on each side}
	Let $H=g^2/2$ at a point chosen according to normalized arclength on
	$\partial P$, and let $H'$ be an independent copy. Then
	$\jm=(h_*^2/2)\mathbb E|H-H'|$ by the definition of $R$.
	We use the concavity of $g$ on each side to bound this quantity from below.
	
	\begin{lemma}\label{fluxspread}
		Let $P$ be a balanced convex $N$-gon whose exterior angles $\alpha_i$
		are not all equal and satisfy $1+\cos\alpha_i\ge2/5$ for every $i$.
		Scale $P$ so that its torsion function $u$ satisfies $\max_P u=1$. Put $m=T(P)/|P|$, $\Delta_s=1-m$ and
		$g=-\partial_\nu u$ on the open sides. With respect to normalized
		arclength on $\partial P$, let $R(s)$ be the fraction of the boundary
		on which $g^2/2\ge s$. Set
		\[
		P_0=\sum_i\tan(\alpha_i/2),\qquad \Rr=P_0/\pi,\qquad
		h_*=\frac{|\partial P|}{2P_0},\qquad
		\jm=h_*^2\int_0^1 R(s)(1-R(s))\dd s.
		\]
		Write $\lambda_m=\Rr h_*\int_m^1 R(s)\dd s$ and let
		$S_{\mathrm c}=\av{R_i^0}$ be the weighted average defined in
		Section~\ref{sumjumps}.
		For $v=g/\sqrt{2m}$ let $\mu=\mathbb E_{\partial P} v$ under
		normalized arclength, and put $\widehat{\jm}=\jm/(h_*^2m)$. Then
		\begin{equation}\label{spread}
			\widehat{\jm}\ge(2+\sqrt3)(1-\mu),\qquad
			\lambda_m\le \Rr h_* m \widehat{\jm},\qquad
			S_{\mathrm{c}}\le 2\left(1-\frac{2\sqrt2}{3\Delta_s h_*}\right)\jm .
		\end{equation}
	\end{lemma}
	\begin{proof}
		On $e_i$ let $p(t)$, $0\le t\le1$, be the increasing quantile
		of $v$, so $|\{x\in e_i:v(x)\le p(t)\}|=t\ell_i$ and $p(0)=0$.
		It is concave since the lengths of the superlevel intervals of $v$
		are concave in the level up to the maximum. For every such quantile,
		\[
		\max\left\{\int_0^1(3/2-t)p^2\dd t,\ \frac34\int_0^1p^2\dd t\right\}
		\le\left(\int_0^1 p\dd t\right)^2 .
		\]
		For $p(t)=\min(t,a)$, $0<a\le1$, the first integral equals the
		right side, and the second is smaller by $a^2(1-a)^2/4$.
		The triangle inequality in the two $L^2$ norms gives the bounds
		for positive combinations, hence by piecewise linear interpolation
		for every increasing concave $p$ vanishing at zero.
		
		By balance $\int p^2=1$. Let $v$ and $\widetilde v$ denote the values
		at two independent uniform points of $e_i$, and write
		$\langle\cdot\rangle_{e_i\times e_i}$ for the corresponding product average. Then
		\[
		\tfrac12\big\langle |v^2-\widetilde v^2|\big\rangle_{e_i\times e_i}
		=\int_0^1(2t-1)p(t)^2\dd t
		\ge 2\{1-(\langle v\rangle_{e_i})^2\}
		\ge (2+\sqrt3)(1-\langle v\rangle_{e_i})
		\]
		since $\langle v\rangle_{e_i}\ge\sqrt3/2$. As $r\mapsto r(1-r)$ is concave, the integral of
		$R(1-R)$ dominates the perimeter-weighted average of these side integrals
		in the height variable $s=mv^2$. This gives the first bound.
		Since $\mathbb E H'=m$, Jensen's inequality gives
		\[
		\int_m^1 R=\mathbb E(H-m)_+
		\le\mathbb E(H-H')_+=\int_0^1R(1-R)=m\widehat{\jm} .
		\]
		Finally $f_*=f_0$ up to $m$, so
		$S_{\mathrm{c}}=2h_*\int_m^1 R(r)\int_m^r(f_*-f_0)\dd s\dd r$.
		Since $R$ is nonincreasing and the inner integral is nondecreasing
		in $r$, Chebyshev's integral inequality bounds the average of their
		product on $(m,1)$ by the product of their averages.
		By Fubini and \eqref{meanK}, $\int_0^1(1-s)f_*\dd s=\Delta_s h_*$,
		so the unweighted mean of the inner integral is
		$h_*-2\sqrt2/(3\Delta_s)$. This proves the last assertion.
	\end{proof}
	
	\subsection{Relating the flux to the angles}
	Put $b_0=\sqrt{1+D/4}$ and $H_*=h_* /(2\sqrt{2m})$. We will use
	\begin{equation}\label{angleflux}
		\sqrt3/2\le\mu\le H_*\le\frac1{b_0^2\mu},\qquad
		2/3<z<9/5 .
	\end{equation}
	Indeed $A=2P_0h_*\sqrt{2m}\,\mu$ by the divergence theorem.
	By Section~\ref{supportvar}, $A\le P_0 h_*^2$ since the sine
	interpolant of $h_i-h_*$ has mean zero, so its angular energy is
	nonnegative. This proves $\mu\le H_*$.
	
	For the upper bound it suffices by \eqref{fibremax} to give the
	polygon circumscribed about the unit disk, of area $P_0$, a trial
	function with value at least $b_0^2P_0/8$ in \eqref{variational}.
	Join the center to vertices and tangency points. On each resulting
	triangle $0<y<1,\ 0<x<py$ with $p=\vpi_i$ use
	\[
	U_0=(1-y^2)/4,\qquad U_1=\frac{3x^2(1-y)}{2(2+3p^2)} .
	\]
	The pieces match on the common rays and vanish on the sides.
	Integration gives on the triangle
	$\int U_0=\int|\nabla U_0|^2=p/16$ and
	$\int U_1=\int|\nabla U_1|^2=\frac12\int\nabla U_0\cdot\nabla U_1
	=p^3/(40(2+3p^2))$.
	Thus, with $\zeta=\av{2\vpi_i^2/(5(2+3\vpi_i^2))}<2/15$,
	the trial function $U_0+(2\zeta U_0-U_1)/(1-4\zeta)$ gives
	$(P_0/8)(1+\zeta/(1-4\zeta))$.
	By \eqref{rational},
	\[
	\frac{2p^2}{5(2+3p^2)}=\frac{2d_i}{5(4+d_i)}
	\ge\frac{d_i}{14}\ge\frac14(1-\arctan(p)/p).
	\]
	Hence $4\zeta\ge1-1/\Rr$, proving the claimed lower bound for the torsional rigidity of the circumscribed polygon.
	It follows that $m/A\ge b_0^2/(8P_0)$, as needed.
	
	Finally $m>2/5$ by \eqref{mdata}, so $z>2/3$. By
	\eqref{spread} and $S_{\mathrm{c}}\ge0$,
	\begin{equation}\label{Ftangent}
		\frac43+\frac{44z}{81}\le F(z):=\frac{2(1+z)^{3/2}}{3\sqrt z}
		=\frac{2}{3\Delta_s\sqrt m}\le 2H_*\le4/\sqrt3 .
	\end{equation}
	The first bound is the tangent at $9/7$ to the convex function $F$.
	At $z=9/5$ it exceeds $4/\sqrt3$, proving \eqref{angleflux}.
	
	\subsection{Proof of the bound on the first Fourier harmonic}
	Let $p=b_0\mu$ and $\mathcal N=|a|/(2\sqrt{\Rr D\jm})$.
	By \eqref{angleflux}, $\sqrt3/2\le p\le1$ and $H_*\le1/(b_0p)$.
	By \eqref{spread},
	\[
	\frac{D}{\widehat{\jm}}\le\frac{4(b_0^2-1)}{(2+\sqrt3)(1-\mu)}
	\le\frac{4b_0(b_0+1)}{2+\sqrt3}p^6\le\frac94 b_0p^6 .
	\]
	Indeed $p^6(b_0-p)$ decreases on $[\sqrt3 b_0/2,1]$, and
	$16(1+\sqrt{53/44})<9(2+\sqrt3)$ with $b_0<\sqrt{53/44}$
	since $\Rr<20/11$.
	
	Divide \eqref{firstbound} by $\sqrt{\Rr D\jm}$ and use
	$\lambda_m\le\Rr h_*m\widehat{\jm}$ to get
	\begin{align*}
		\mathcal N&\le\sqrt{\frac{D}{\widehat{\jm}}}
		\left(\frac1{\sqrt{6+4z}}+
		\frac{\sqrt{\Rr}H_*z}{4\sqrt2}(1-\delta^2)\right)
		+\delta\sqrt{\frac{\Rr H_*}{12}}z^{3/4},\\
		\frac{\mathcal N}{\sqrt{b_0}}&\le
		\frac{3p^3}{2\sqrt{6+4z}}+\sqrt{\frac{\Rr}{2b_0^2}}
		\left\{\frac{3zp^2}{8}(1-\delta^2)+
		\frac{z^{3/4}}{\sqrt{6p}}\delta\right\}.
	\end{align*}
	Completing the square bounds the braces by
	$3zp^2/8+\sqrt z/(9p^3)$. Use
	$\sqrt{\Rr/(2b_0^2)}\le\sqrt{40/53}<7/8$ and $2\sqrt z\le1+z$.
	As $1-S_{\mathrm{c}}/\jm\ge b_0pF(z)-1$ by \eqref{spread},
	\eqref{upperpure} follows if
	\begin{equation}\label{lastscalar}
		1+\left\{\frac{3p^3}{2\sqrt{6+4z}}+
		\frac78\left(\frac{3zp^2}8+\frac{1+z}{18p^3}\right)\right\}^2
		<p\left(\frac43+\frac{44z}{81}\right).
	\end{equation}
	The left side minus the right side is convex in each variable separately.
	It suffices to check the corners of $[5/6,1]\times[2/3,9/5]$.
	At $z=2/3,9/5$ bound the coefficient of $p^3$ by $13/25,5/12$,
	respectively. At $p=5/6$ the resulting left sides are less than
	$7/5,9/5$, respectively, and at $p=1$ less than $169/100,231/100$.
	All four values lie below the corresponding right sides.
	
\begin{proof}
We work in the normalization $\max_Pu=1$; since scaling preserves the exterior angles and $\TT$, it does not affect the sign of $D\TT$. Let $V=V^{\mathrm{test}}$ and $q_*=1+\rho$. Since $\cos\alpha_i-\rho=q_i-q_*$ and $\lambda_i^2=q_i d_i$, \eqref{directangle} becomes
\[
V_i^{\mathrm{test}}
=\frac12\min\left\{\lambda_i,\frac{q_i-q_*}{\lambda_i}\right\}
=\lambda_i\min\left\{\frac12,\frac{q_i-q_*}{2q_i d_i}\right\}.
\]
Thus $V_i=\lambda_i\xi_i$ with $\xi_i$ as in \eqref{wcut}. By the discussion following \eqref{wcut}, $q_*$ is uniquely determined by $\sum_iV_i=0$; for this choice,
\[
\Gamma=-2\av{\xi_i}>0,\qquad C_i=1-2\xi_i\ge0,\qquad R_i^0=(\Lambda_*,\aff_i-f_0)\ge0,
\]
the last inequality holding because $\Lambda_*\ge0$ and $f\ge f_0$. The angles are not all equal and $q_i\ge2/5$, so Lemmas~\ref{rectgood} and~\ref{angularuniform} apply; these estimates, as well as \eqref{upperpure}, are independent of the present proposition.

From \eqref{widentity}, dropping $C_iR_i^0\ge0$ and $\mathcal R\ge0$, and using Lemma~\ref{angularuniform}, we obtain
\[
\frac{A^2}{P_0}D\TT[V]
\ge \Gamma\bigl(\jm-S_{\mathrm{c}}\bigr)
+\frac{K(\Psi)}{P_0}
+\av{x_i|\omega_i|^2}
\ge \Gamma\left(\jm-S_{\mathrm{c}}-\frac{|a|^2}{4\Rr D}\right).
\]
By \eqref{upperpure}, $|a|^2<4\Rr D(\jm-S_{\mathrm{c}})$, so the last expression is strictly positive. Since $\Gamma>0$ and $P_0>0$, $D\TT[V]>0$, which is \eqref{geodirect}.
\end{proof}
	
	\section{A monotone deformation to the regular polygon}\label{application}
	
	The flow with fixed normals gives the first comparison in
	\eqref{twoflows}. From its limit we now evolve on the balanced
	family in $\X$.
	
	\subsection{Evolution of the normal directions}\label{gradangles}
	On $\widehat P(\alpha,n_1)$ put
	\[
	\mathcal B_i=-\int_{e_i}(\sigma-\ell_i/2)(g^2-2m)\dd\sigma
	=W(p_i)-W(p_{i+1}).
	\]
	Summing by parts in \eqref{angularF} gives
	$\dd\TT=\sum_i\mathcal B_i\dd\theta_i$ and $\sum_i\mathcal B_i=0$.
	Thus the $\mathcal B_i$ are the analytic gradient components in the
	absolute angles by Theorem~\ref{fixednormal} and
	Proposition~\ref{variation}. Gradient ascent in the normal angles,
	$\dot\theta_i=\mathcal B_i$, induces the following system for the
	exterior angles
	\begin{equation}\label{torques}
		\dot\alpha_i=V_i(\alpha):=\mathcal B_{i+1}(\alpha)-\mathcal B_i(\alpha).
	\end{equation}
	Along this flow,
	\begin{equation}\label{angularincrease}
		D\TT[V]=\sum_i \mathcal B_i^2 .
	\end{equation}
	
	Subtracting $\mathcal B_1$ from every angular velocity fixes
	$n_1$ without changing either formula. For this choice the polygon is
	$\widehat P(\alpha(t),n_1)$. By uniqueness for this analytic
	system, vanishing of all $\mathcal B_i$ at any time forces a
	constant trajectory. Thus every nonconstant trajectory has
	strictly increasing $T$.
	
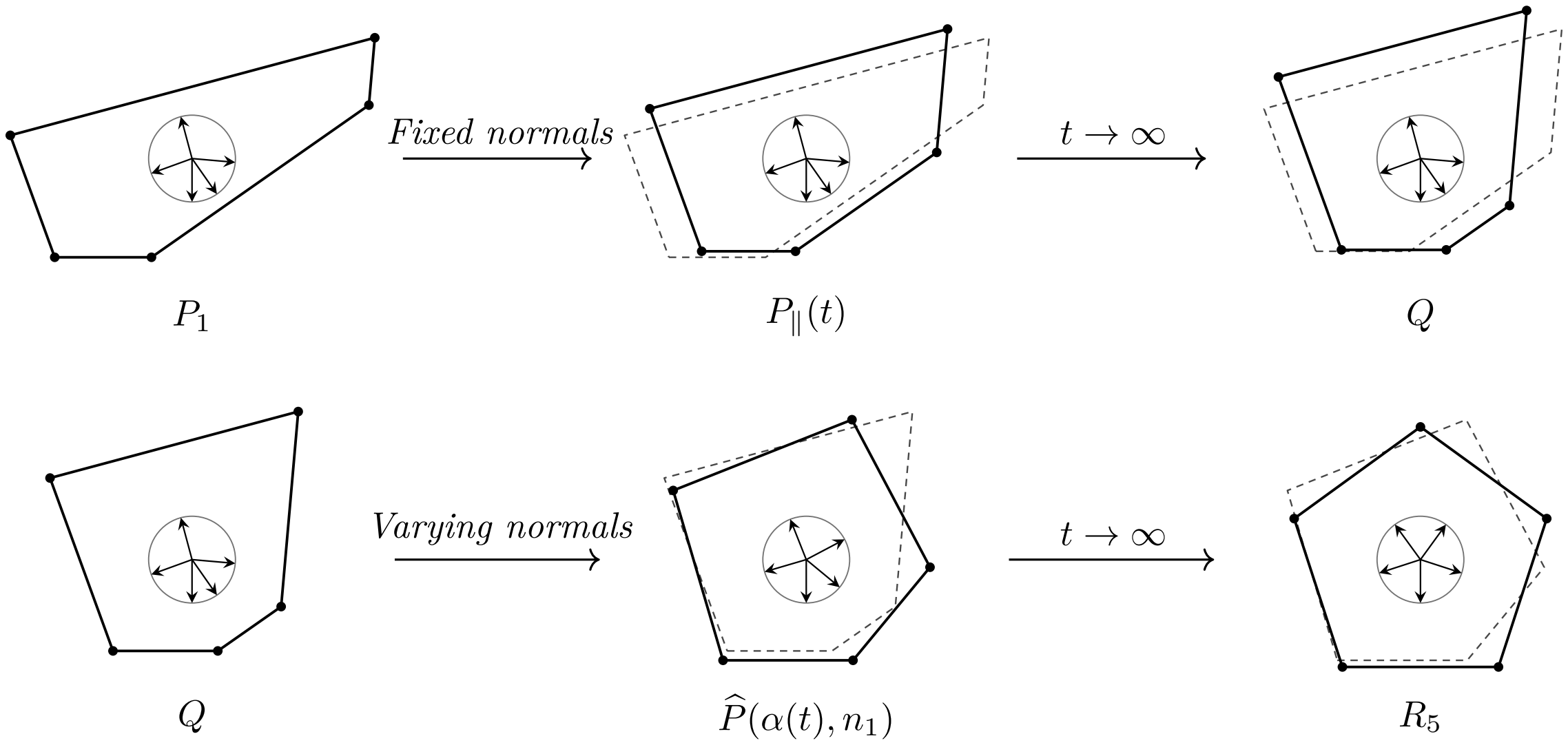
\begin{figure}[htbp]
		\centering
		\begin{tikzpicture}[
			x=.126\linewidth,y=.126\linewidth,
			font=\small, line join=round,
			old/.style={black!72,line width=.44pt,dash pattern=on 2pt off 1.6pt},
			now/.style={line width=.72pt,mark=*,mark size=.95pt},
			flow/.style={->,line width=.6pt,shorten >=1pt}]
			\def\pfP{(-0.6707469,-0.4825279) (-0.1981593,-0.4825279)
				(0.8638768,0.2611177) (0.8926933,0.5904917) (-0.8876638,0.1134465)}
			\def\pfPt{(-0.5107265,-0.4531664) (-0.0525975,-0.4531664)
				(0.6373967,0.0299727) (0.6901575,0.6330311) (-0.7642302,0.2433291)}
			\def\pfQ{(-0.3861222,-0.4462755) (0.1258740,-0.4462755)
				(0.4352589,-0.2296419) (0.5186493,0.7235151) (-0.6936600,0.3986778)}
			\def\pfQs{(-0.4064171,-0.4921651) (0.2284262,-0.4921651)
				(0.6044793,-0.0372165) (0.2233735,0.6837507) (-0.6498618,0.3377960)}
			\def\pfR{(234:.64852517) (306:.64852517) (18:.64852517)
				(90:.64852517) (162:.64852517)}
			\newcommand{\pfpanel}[5]{%
				\begin{scope}[shift={#1}]
					\if\relax\detokenize{#2}\relax\else
					\draw[old] plot coordinates {#2} -- cycle;
					\fi
					\draw[now] plot coordinates {#3} -- cycle;
					\draw[black!55,line width=.35pt] (0,0) circle[radius=.212];
					\foreach \ang in {#5}
					\draw[->,>=stealth,line width=.42pt] (0,0) -- (\ang:.212);
					\node at (0,-.768) {$#4$};
			\end{scope}}
			\pfpanel{(0,0)}{}{\pfP}{P_1}{-90,-55,-5,105,200}
			\pfpanel{(3,0)}{\pfP}{\pfPt}{P_\parallel(t)}{-90,-55,-5,105,200}
			\pfpanel{(6,0)}{\pfPt}{\pfQ}{Q}{-90,-55,-5,105,200}
			\pfpanel{(0,-1.96)}{}{\pfQ}{Q}{-90,-55,-5,105,200}
			\pfpanel{(3,-1.96)}{\pfQ}{\pfQs}{\widehat P(\alpha(t),n_1)}
			{-90,-39.5766,27.8611,111.6123,196.3475}
			\pfpanel{(6,-1.96)}{\pfQs}{\pfR}{R_5}{-90,-18,54,126,198}
			\draw[flow] (1.03,0) -- (1.97,0) node[midway,above] {\itshape Fixed normals};
			\draw[flow] (4.03,0) -- (4.97,0) node[midway,above] {$t\to\infty$};
			\draw[flow] (.99,-1.96) -- (2.01,-1.96) node[midway,above] {\itshape Varying normals};
			\draw[flow] (3.99,-1.96) -- (5.01,-1.96) node[midway,above] {$t\to\infty$};
		\end{tikzpicture}
		\caption[The two flows for an asymmetric pentagon]{Numerical evolution of an asymmetric pentagon.
			In the top row the parallel flow \eqref{parflow} takes the initial
			pentagon $P_1$ to the balanced pentagon $Q$ in the limit.
			In the bottom row the gaps evolve by \eqref{torques} starting from $Q$
			at $t=0$. The first normal stays fixed and the polygon converges to $R_5$. Dashed outlines show the preceding polygon
			in each row. The arrows inside each pentagon indicate its outward normals.}
		\label{fig:pentagon-flows}
	\end{figure}

	In Figure~\ref{fig:pentagon-flows}, $P_1$ is the initial pentagon
	in $\X$, $\alpha^0$ is its vector of exterior angles, and
	$P_\parallel(t)$ is the solution of \eqref{parflow} starting at
	$P_1$. The two rows meet at the balanced pentagon
	$Q=\widehat P(\alpha^0,n_1)$.
	
	\subsection{Compactness of the trajectories}
	A limiting straight side may carry several marked subsegments.
	Balance on each of them will force the outermost normals apart.
	
	\begin{proposition}\label{anglecompact}
		Let $\mathcal D=\{\alpha\in(0,\pi)^N:\sum_i\alpha_i=2\pi\}$.
		For $\alpha\in\mathcal D$, let $\TT(\alpha)$ be the torsional rigidity
		of the unit-area balanced polygon $\widehat P(\alpha,n_1)$ of
		Theorem~\ref{fixednormal}. Let $\mathcal B_i(\alpha)$ denote the negative
		of the centered first moment of the squared normal derivative of its
		torsion function on side $e_i$, as in Section~\ref{gradangles}.

		For $\alpha^0\in\mathcal D$, consider the initial value problem for the angular flow
		\eqref{torques},
		\[
		\dot\alpha_i=\mathcal B_{i+1}(\alpha)-\mathcal B_i(\alpha),
		\qquad \alpha(0)=\alpha^0.
		\]
		For every such $\alpha^0$ the solution exists for all $t\ge0$, and its trajectory has compact closure in
		$\mathcal D$. Every accumulation point as $t\to\infty$ is a critical
		point of $\TT$ on $\mathcal D$.
	\end{proposition}
\begin{proof}
Let $[0,t_{\max})$ be the maximal forward interval of the solution, and write $P(t)=\widehat P(\alpha(t),n_1)$, $u(t)=u_{P(t)}$, $T(t)=\TT(\alpha(t))$, and $T_0=T(0)$. From \eqref{angularincrease},
\[
T'(t)=\sum_{i=1}^N\mathcal B_i(\alpha(t))^2\ge0,
\]
so $T(t)\ge T_0$. Let $D$ be the length of a diameter of $P(t)$, on a line $\ell$, and let $b_1,b_2$ be the distances from $\ell$ to the two supporting lines parallel to $\ell$. The two triangles with base the diameter and third vertices on these lines lie in $P(t)$, so $D(b_1+b_2)/2\le1$. Writing $b=b_1+b_2$, the maximum principle applied to the strip solution $y(b-y)/2$ gives $u(t)\le b^2/8$; since the area is one, $T(t)\le b^2/8$. Thus $b\ge\sqrt{8T_0}$ and $D\le2/b\le1/\sqrt{2T_0}$. All vertices are therefore bounded (the vertex mean is zero), and the normals are bounded as well. Passing to a subsequence along any sequence of times gives
\[
p_i(t_k)\longrightarrow p_i^*,\qquad
n_i(t_k)\longrightarrow n_i^*,\qquad
\alpha_i(t_k)\longrightarrow\alpha_i^* .
\]
The labelled points remain cyclically ordered, so the limit is a closed convex polygonal chain, possibly with repeated vertices, of area one by the area formula for polygons. Write $P_*$, $u_*$, $T_*$, and $g_*=-\partial_\nu u_*$ for the limiting polygon, its torsion function, its torsion rigidity, and its boundary flux.

A side whose length tends to zero cannot collapse to a genuine corner: at a genuine corner the two neighboring sides of positive limiting length bound a sector of opening at most $\omega_0<\pi$ with pole close to the collapsing side, so Remark~\ref{uniform} gives $\sup g\to0$; but balance gives average $g^2=2T(t)\ge2T_0>0$, a contradiction. Hence such a side can occur only inside a straight side of the limit, where the supporting normal is unique.

Let $I=\{i,\ldots,j\}$ be a maximal cyclic group of labels with the same limiting normal $n$. Its first and last edges have positive limiting length: if, say, $e_i$ had zero limiting length, then $p_i^*=p_{i+1}^*$ would lie on the supporting lines with normals $n$ and $n_{i-1}^*\neq n$, hence be a genuine corner, and $e_i$ would collapse there, which is impossible. The same applies to $e_j$; in particular, every maximal group has positive total limiting length.

We next pass to the limit in the centered first moments. Fix a positive-length limiting side of length $L$ and a positive-length subsegment. Align its midpoint and tangent with those of the limit by rigid motions tending to the identity. Uniform convergence of the support functions traps $P(t_k)$ between $(1\pm o(1))$-dilates of $P_*$ about an interior point, so the maximum principle and scaling give uniform convergence of the zero-extended $u(t_k)$, hence $T(t_k)\to T_*$. On a compact subset of the open subsegment, convexity gives a common inner half-disk; both $u(t_k)$ and $u_*$ vanish on the side line, so odd reflection and interior gradient estimates give $\nabla u(t_k)\to\nabla u_*$ uniformly. Since $g\le\diam P(t_k)/2$, the portions near the endpoints contribute only $o(1)$. Thus, for each label $i$ with positive limiting length, $\mathcal B_i(\alpha(t_k))$ converges to the negative of the centered first moment of $g_*^2$ on the corresponding marked subsegment of $\partial P_*$.

On a limiting side of a maximal group with at least two labels, the first and last labels have positive limiting length, so there are at least two positive-length subsegments. Put
\[
H(x)=g_*^2(x)-2T_*.
\]
Balance gives $\int H=0$ on each positive-length subsegment, hence on $[0,L]$. By Lemma~\ref{strict}, $g_*$ is concave, positive in the interior, and vanishes at the endpoints; $H$ is negative near both endpoints and has zero mean, so it has signs $-,+,-$ and exactly two zeros $r_1<r_2$. Let
\[
J_*(x)=\int_0^xH(r)\dd r .
\]
Then $J_*$ decreases on $[0,r_1]$, increases on $[r_1,r_2]$, and decreases on $[r_2,L]$; its minimum at $r_1$ is negative, and its maximum at $r_2$ is positive since $J_*(L)=0$. Hence $J_*$ has exactly one interior zero $x_0$. Every positive-length subsegment has zero $H$-integral, so $J_*$ vanishes at its endpoints. Since these subsegments partition $[0,L]$, with the first starting at $0$ and the last ending at $L$, and the only zeros of $J_*$ are $0,x_0,L$, there can be at most two of them; when two, they are $[0,x_0]$ and $[x_0,L]$. Thus for a group with at least two labels, its first and last subsegments are these.

For the first label $i$, the convergence above, $\int_0^{x_0}H=0$, and integration by parts yield
\[
\mathcal B_i(\alpha(t_k))
\longrightarrow
-\int_0^{x_0}\left(x-\frac{x_0}{2}\right)H(x)\dd x
=-\int_0^{x_0}xH(x)\dd x
=\int_0^{x_0}J_*(x)\dd x<0 .
\]
Similarly, for the last label $j$,
\[
\mathcal B_j(\alpha(t_k))
\longrightarrow
-\int_{x_0}^{L}\left(x-\frac{L+x_0}{2}\right)H(x)\dd x
=-\int_{x_0}^{L}xH(x)\dd x
=\int_{x_0}^{L}J_*(x)\dd x>0 .
\]
Suppose some gap has infimum zero on $[0,t_{\max})$. Among all cyclic
strings of consecutive gaps whose sum has infimum zero, choose one of
maximal length and write $b=\alpha_i+\cdots+\alpha_{j-1}$. For each
sufficiently large $k$, let $t_k$ be the first time at which $b(t_k)=1/k$.
Such a time exists by continuity, and $\dot b(t_k)\le0$ since $b(0)>1/k$.

By maximality, both $\alpha_{i-1}+b$ and $b+\alpha_j$ have positive
infima. Thus the two neighboring gaps stay bounded away from zero along
$(t_k)$. Passing to a subsequence on which the vertices and normals converge,
we obtain a maximal group $\{i,\ldots,j\}$ of coincident limiting normals.
The two limits above and \eqref{torques} now give
\[
\dot b(t_k)=\mathcal B_j(\alpha(t_k))-\mathcal B_i(\alpha(t_k))>0
\]
for all sufficiently large $k$, a contradiction. Hence every gap is
bounded away from zero.

It remains to rule out a gap approaching $\pi$. Suppose $\alpha_i\to\pi$ along a sequence. After a further subsequence, let $p_i^*$ and $n_i^*$ be the limiting vertices and normals. Then $n_i^*$ and $n_{i+1}^*$ are antipodal, so all limiting normals lie in a closed semicircle. However, the nonzero limiting edges form a closed polygonal chain of area one, so $\sum_i\ell_i^*n_i^*=0$ with not all $\ell_i^*$ zero. If all $n_i^*$ lie in $\{n:u\cdot n\ge0\}$, then $0=\sum_i\ell_i^*\,u\cdot n_i^*$ forces $u\cdot n_i^*=0$ for every positive-length edge; all positive-length edges are parallel, so the area is zero, a contradiction. Hence no gap approaches $\pi$.

Thus the trajectory cannot approach the boundary of $\mathcal D$ through $0$ or $\pi$ gaps. Together with the boundedness of vertices and normals, this makes its closure in $\mathcal D$ compact. If $t_{\max}<\infty$, the analytic vector field can be continued past $t_{\max}$, a contradiction; hence the solution exists for all $t\ge0$.

Finally, let $\alpha^*$ be an accumulation point as $t\to\infty$. Since the trajectory stays in a compact subset of $\mathcal D$ and $\TT$ is continuous, $T(t)$ is bounded, hence has a finite limit. If some $\mathcal B_i(\alpha^*)\neq0$, choose a neighborhood $U$ of $\alpha^*$ and $c>0$ with $\sum_i\mathcal B_i(\alpha)^2\ge c$ on $U$; by continuous dependence on initial data and boundedness of the vector field, trajectories starting near $\alpha^*$ stay in $U$ for a fixed time $\eta>0$. For $t_k\to\infty$ with $\alpha(t_k)\to\alpha^*$, integrating \eqref{angularincrease} gives
\[
T(t_k+\eta)-T(t_k)\ge c\eta
\]
for all large $k$, contradicting the convergence of $T$. Hence $\mathcal B_i(\alpha^*)=0$ for all $i$. By \eqref{angularF}, for a tangent variation $V$ at $\alpha^*$, $D\TT(\alpha^*)[V]$ is a positive multiple of $\sum_iW(p_{i+1}^*)V_i$, which vanishes for all $V$ with $\sum_iV_i=0$ exactly when all $W(p_i^*)$ are equal; this is equivalent to $\mathcal B_i(\alpha^*)=W(p_i^*)-W(p_{i+1}^*)=0$ for every $i$. Thus $\alpha^*$ is a critical point of $\TT$ on $\mathcal D$.
\end{proof}
	
	\subsection{Convergence and the equality case}
	\begin{proof}[Proof of Corollary~\ref{generalbest}]
		Set $P_1=A^{-1/2}(P-\bar p)$, so $T(P_1)=T(P)/A^2$. Let
		$\alpha^0$ and $n_1$ be its exterior angles and first normal.
		By Theorem~\ref{fixednormal}, the solution $P_\parallel(t)$ of
		\eqref{parflow} starting at $P_1$ converges to
		$Q=\widehat P(\alpha^0,n_1)$.
		
		Start \eqref{torques} at $\alpha^0$. Proposition~\ref{anglecompact}
		gives compact closure in $\mathcal D$. Every limit point at infinite
		time is critical for $\TT$, hence gives a stationary representative
		by \eqref{envelope}. Theorem~\ref{generalrigid} leaves only
		$\alpha^*$, so the entire trajectory converges to $\alpha^*$ and
		the polygons converge to the regular representative.
		
		Let $h(t)$ be the supports along $P_\parallel(t)$ and let $L$ be
		the matrix for its fixed normals. Integrate \eqref{parenergy} and
		\eqref{angularincrease} separately up to finite times and pass to
		the limits just proved. The intermediate value $T(Q)=\TT(\alpha^0)$
		cancels, giving
		\begin{equation}\label{flowdeficit}
			T(R_N)-\frac{T(P)}{A^2}
			=\int_0^\infty\!\! \big(-\dot h(t)^{\mathsf T}L\dot h(t)\big)\dd t
			+\int_0^\infty\!\!\sum_{i=1}^N\mathcal B_i(\alpha(t))^2\dd t .
		\end{equation}
		Both integrals are finite and nonnegative. By \eqref{parenergy}
		the first vanishes exactly when $P_1=Q$. By continuity and
		uniqueness for \eqref{torques}, the second vanishes exactly when
		all centered first moments of $Q$ vanish initially. Since $Q$ is balanced,
		this is equivalent to its regularity by Theorem~\ref{generalrigid}.
		Thus equality holds precisely for regular polygons.
	\end{proof}
	
	The identity \eqref{flowdeficit} separates the gain at fixed
	normals from the gain due to their rotation. For tangential polygons
	our estimate~\cite[Theorem~1.1]{GHL} bounds the deficit from below
	in terms of angular asymmetry and a squared perimeter term. Throughout \eqref{flowdeficit}
	the number of sides is fixed. The strict increase of $T(R_N)$
	with $N$ is a separate comparison we proved in~\cite{GHL,GHLZ}.
	
	\begin{remark}
		The two flows give a continuous deformation through convex $N$-gons.
		For $0\le r<1/2$ take $P_\parallel(2r/(1-2r))$. At $r=1/2$ take
		$Q$, and for $1/2<r<1$ take
		$\widehat P(\alpha((2r-1)/(1-r)),n_1)$. Set the endpoint at $r=1$
		equal to $\widehat P(\alpha^*,n_1)$. The two convergence statements
		give continuity at the joining point and at the endpoint. Applying
		$x\mapsto\bar p+\sqrt A\,x$ throughout restores the original area
		and initial polygon. Torsional rigidity is nondecreasing along this
		path and increases strictly on each nonconstant stage.
	\end{remark}

	\section*{Research story and use of AI tools}
	
	Earlier work by some of us on fail points~\cite{LiYao,LXYY} led us to examine how
	$|\nabla u|$ varies along a side. In a triangle with horizontal base,
	the interior nodal line $u_x=0$ joins the maximizer of $|\nabla u|$
	on the base to the opposite vertex. Our first coordinate $\theta$ is constant
	on each of the two branches separated by $c$, with values differing by $\pi$.
	
	Fragal\`a~\cite[slide~24]{discrete} formulated the discrete Serrin
	conjecture in terms of (Par) and (Rot). In our earlier work on
	geometric flows~\cite[Question~7.1 and the paragraph following it]{HLXY}
	we asked which polygons satisfy (Par) alone. Our aim was a common
	approach to torsion and the first Dirichlet eigenvalue by flows
	preserving area and the number of sides.
	
	The uniqueness theorem of Bucur and Fragal\`a~\cite{BF} under a
	perimeter constraint suggested fixing the normals first. At fixed
	area the unknown side lengths enter the balance equations. The local
	and global results of Bogosel, Bucur and Fragal\`a~\cite{local,global}
	on the optimality of the regular polygon sharpened our interest in
	a question raised by Bogosel and
	Bucur~\cite{BB} and by Bonacini, Cristoferi and Topaloglu~\cite{BCT}.
	Can a nonregular polygon be stationary?
	
	Our work on steady Euler flows~\cite{GXX,GLXX} suggested
	$s=u+|\nabla u|^2/2$, whose level curves are orthogonal to those
	of $\theta$. We also drew on the monotonicity of the $P$-function
	along gradient trajectories in our work on the Liouville
	equation~\cite{GLWX}. These ideas and our choice of geometric
	flows predated our use of AI on this problem.
	
	Our idea was to classify all balanced convex polygons by solving
	(Par) at fixed normals and then to study (Rot) on this family.
	We devised the parallel flow and the strategy for the first step.
	ChatGPT (OpenAI) helped us check our proof of existence and
	uniqueness up to translation for prescribed area and admissible
	normals, including the characterization of the balanced polygon
	as the maximizer of $T$ (Theorem~\ref{fixednormal} and~\eqref{fibremax}).
	
	For (Rot), the signs of the centered first moments were crucial in the triangle
	argument of Fragal\`a and Velichkov~\cite{FV} and in our flows~\cite{HLXY}.
	Our work on Robin torsion~\cite{LY} suggested expressing these moments
	as differences of vertex values of an Airy stress function. ChatGPT
	helped us find the test velocities~\eqref{directangle} that widen
	smaller exterior angles and narrow larger ones. This let us rule out
	nonregular stationary convex polygons without determining the sign
	of each moment (Lemma~\ref{angles} and Proposition~\ref{geogain}).
	
	ChatGPT also helped us check computations and simplify proofs.
	Since none of us is a native speaker of English, we used ChatGPT
	for translation and to help draft and revise the manuscript in English.
	We independently verified all arguments and computations and
	take full responsibility for the manuscript.
	
	We have extended the method to the first Dirichlet eigenvalue.
	For prescribed area and admissible normals, the analogous balance
	condition characterizes the unique minimizer up to translation.
	At fixed area, a convex $N$-gon is stationary if and only if it is
	regular. We will present these results and our flow proof of the
	polygonal Faber--Krahn inequality in a separate paper.

\end{document}